\documentclass[preprint,12pt]{elsarticle}

\usepackage{lmodern}
\usepackage{amsmath,amssymb,amsthm}
\usepackage{booktabs}
\usepackage{graphicx}
\usepackage{subcaption}
\usepackage{tikz}
\usetikzlibrary{arrows.meta,positioning,patterns,fit,backgrounds,shapes.geometric,shapes.misc}
\usepackage[hidelinks]{hyperref}
\usepackage{xcolor}
\usepackage[margin=1in]{geometry}

\newtheorem{proposition}{Proposition}
\newtheorem{lemma}{Lemma}
\newtheorem{corollary}{Corollary}
\theoremstyle{remark}
\newtheorem{remark}{Remark}

\newcommand{\dd}{\,\mathrm{d}}
\newcommand{\R}{\mathbb{R}}
\newcommand{\E}{\mathbb{E}}
\newcommand{\uh}{\widehat u}
\newcommand{\Vf}{V_{\mathrm f}}
\newcommand{\avg}[1]{\langle #1\rangle_w}
\newcommand{\sw}{\sigma_w}
\newcommand{\seps}{s_\tau}

\journal{Communications in Nonlinear Science and Numerical Simulation}

\begin{document}

\begin{frontmatter}

  \title{DeepONet-based robust topology optimization under uncertainty}

  \author[a]{Jing Li}
  \ead{betterljing@163.com}
  \author[b]{Olga Mula}
  \ead{olga.mula.hernandez@univie.ac.at}
  \author[c]{Helin Gong}
  \ead{gonghelin@sjtu.edu.cn}
  \author[a,d]{Shengfeng Zhu\corref{cor1}}
  \ead{sfzhu@math.ecnu.edu.cn}
  \cortext[cor1]{Corresponding author.}
  \address[a]{School of Mathematical Sciences, East China Normal University, Shanghai 200241, China}
  \address[b]{Faculty of Mathematics, University of Vienna, 1090 Vienna, Austria}
  \address[c]{Paris Elite Institute of Technology, Shanghai Jiao Tong University, Shanghai 200240, China}
  \address[d]{Key Laboratory of Mathematics and Engineering Applications \& Shanghai Key Laboratory of Pure Mathematics and Mathematical Practice, East China Normal University, Shanghai 200241, China}

  \begin{abstract}
Robust topology optimization (RTO) seeks designs whose performance is insensitive to uncertainties in loads and material properties. We consider the minimization of a weighted sum of the mean and the standard deviation of the compliance, which requires the displacement and its sensitivity for many random realizations in every design update and thus dominates the computational cost. We propose a fully neural approach, DeepONet-RTO, in which a Fourier phase-field network represents the design and a deep operator network (DeepONet) predicts the displacements of all realizations at once. DeepONet is trained online without labelled data by minimizing the potential energy at the current design; its single-layer Fourier-feature trunk provides analytic spatial derivatives and a spatial basis shared by all realizations. The predicted displacements give the sensitivity of the robust objective, which drives the next design update. We show that a constant bias in the predicted compliance does not affect the standard-deviation term, whose accuracy instead depends on the fluctuation of the surrogate error relative to the compliance spread. On six two- and three-dimensional benchmarks, DeepONet-RTO yields designs close to those of a GPU-parallel finite element counterpart (FEM-RTO) in most cases, and is considerably faster for large sample sizes and in three dimensions.
\end{abstract}


\end{frontmatter}

\section{Introduction}
\label{sec:intro}

Topology optimization (TO) seeks the distribution of material in a design domain that optimizes a physical performance measure under resource constraints. Since the homogenization method~\cite{bendsoe1988}, density-based (SIMP)~\cite{bendsoe2003}, level-set methods~\cite{wang2003levelset,allaire2021} and phase-field approaches~\cite{li2025eig,jin2025stokes} have been developed and applied to structural, thermal and fluid problems; see the reviews~\cite{sigmund2013,deaton2014}. The phase-field approach represents the design by a continuous field with a diffuse interface and adds a Ginzburg--Landau energy, consisting of a gradient term and a double-well potential, to the objective~\cite{bourdin2006,takezawa2010}. This regularization yields a well-posed problem with an intrinsic length scale and allows topological changes without filtering, at the price of resolving the diffuse interface, which makes the state and adjoint solves of every iteration costly~\cite{jin2024,hu2023}.

Designs optimized for nominal data may lose their performance when loads, material properties or geometry deviate from the nominal values. This has motivated robust topology optimization (RTO). Uncertainty in TO has therefore been studied with respect to random loads~\cite{guest2008,zhao2014,liu2018}, spatially varying material properties modelled as random fields~\cite{asadpoure2011,tootkaboni2012,chen2010}, and manufacturing and geometric imperfections~\cite{wang2011,schevenels2011,karnath2026}. The formulations differ in how risk is measured. A \emph{risk-neutral} formulation minimizes the expected value of the response: the designer cares only about the average performance and is indifferent to how strongly it varies between realizations. A \emph{risk-averse} formulation also penalizes unfavourable variability, so that two designs with the same mean are distinguished by the spread or the tail of their responses~\cite{conti2009,kouri2016}. Robust formulations are the most common risk-averse choice in TO; they minimize a weighted sum of the mean and the standard deviation (or variance) of the response~\cite{chen2010,dunning2013,asadpoure2011}. Reliability-based formulations impose probabilistic constraints on limit states~\cite{kharmanda2004,de2021rbto}, worst-case formulations optimize over bounded uncertainty sets~\cite{bental1997,liu2018}, and risk measures such as the conditional value-at-risk control the tail of the distribution~\cite{kouri2016}. A comparison of several of these families is given in~\cite{dasilva2020}. We adopt the mean--standard-deviation formulation, which contains the risk-neutral problem as a special case and requires only low-order statistics.

Whatever the formulation, the dominant cost is the propagation of the uncertainty through the state equation in every design iteration. Polynomial chaos and stochastic collocation are accurate for smooth dependence on few random variables, but their cost grows rapidly with the stochastic dimension~\cite{tootkaboni2012,lazarov2012,keshavarzzadeh2016,keshavarzzadeh2017}. Sampling methods avoid this barrier but require many state solves per iteration, which has motivated multi-GPU implementations~\cite{martinezfrutos2016}, stochastic reduced-order models~\cite{torres2021}, stochastic-gradient and bi-fidelity schemes that draw only a few samples per update~\cite{de2020,de2020bf}, and multifidelity Monte Carlo estimators~\cite{hyun2026}. In the phase-field setting, Li et al.~\cite{li2025multimode} combined a multimode representation of the displacement with Monte Carlo sampling, and the multimode Monte Carlo approach has also been applied to shape and topology optimization of a random Bernoulli free boundary problem~\cite{li2026bernoulli}. In all these approaches the finite-element (FE) solve of one realization remains the elementary unit of work, so the cost of an iteration grows with the number of samples.

Neural networks have entered TO in two largely separate roles. As regression surrogates, they replace expensive statistical evaluations~\cite{patel2012,keshavarzzadeh2021}, but they are trained on discrete, mesh-bound input--output data. As representations, they parameterize either the design or the state. Coordinate networks give mesh-independent, differentiable designs whose resolution is decoupled from the analysis grid~\cite{hoyer2019,chandrasekhar2021,zehnder2021}, and Li et al.~\cite{li2026apffnn} embedded the Ginzburg--Landau energy in the loss of a Fourier-feature phase-field network. On the state side, physics-informed and energy-based networks approximate the displacement without labelled data~\cite{raissi2019,e2018,samaniego2020} and have been coupled with TO~\cite{jeong2023}, but they must be retrained whenever loads or coefficients change. Operator networks remove this restriction: DeepONet~\cite{lu2021} and neural operators~\cite{li2020fno,kovachki2023} learn maps between function spaces, can be trained in a physics-informed or variational manner without labels~\cite{wang2021,goswami2022}, and have been used inside deterministic SIMP iterations~\cite{erzmann2024} and for forward uncertainty propagation~\cite{de2023bideeponet}. To our knowledge, they have not been integrated into a robust design formulation, and the extension of neural phase-field TO to uncertain problems is identified as open in~\cite{li2026apffnn}.

The combination is attractive for a structural reason. A DeepONet separates the dependence on the spatial coordinates (trunk) from the dependence on the random parameters (branch). At every training step the spatial basis and its derivatives are evaluated once and shared by all random realizations, so that the cost of the state evaluation depends only weakly on the number of samples, whereas an FE solver needs one factorization per realization.

The contributions of this paper are as follows.
\begin{enumerate}
\item A fully neural RTO method, DeepONet-RTO, which couples a Fourier phase-field design network with a DeepONet trained online by potential-energy minimization; its single-layer Fourier-feature trunk gives analytic spatial derivatives that are shared by all realizations.
\item A sensitivity analysis and surrogate-error bounds for the robust objective, which show that its standard-deviation term depends on the surrogate-error fluctuation relative to the compliance spread.
\item A comparison with a GPU-parallel finite-element counterpart, FEM-RTO, on six two- and three-dimensional benchmarks, showing that DeepONet-RTO is considerably faster for large sample sizes and in three dimensions, with comparable designs in most cases.
\end{enumerate}

The paper is organized as follows. Section~\ref{sec:problem} states the robust optimization problem and the state and design updates at the continuous level. Section~\ref{sec:method} presents the neural representations, the sensitivity, the algorithm and the FE reference method. Section~\ref{sec:analysis} analyses the state loss and the propagation of surrogate errors into the robust objective. Section~\ref{sec:numerics} reports the numerical experiments, and Section~\ref{sec:conclusions} concludes.

\section{Model formulation for robust topology optimization}
\label{sec:problem}

\subsection{Random linear elasticity}

Let $D\subset\R^{d}$, $d\in\{2,3\}$, be an open bounded Lipschitz domain with its boundary $\partial D=\Gamma_D\cup\Gamma_N\cup\Gamma_0$, where the structure is clamped on $\Gamma_D$, which has positive surface measure, loaded on $\Gamma_N$ and traction free on $\Gamma_0$. Let $\xi\in\Xi\subset\R^{d_\xi}$ be a random vector of dimension $d_\xi$ with law $\pi$ collecting the material and load uncertainties. We write $\xi=(\xi_E,\xi_t)$, where $\xi_E$ collects the material parameters and $\xi_t$ the load parameters; in all examples $\xi_E$ and $\xi_t$ are independent, i.e.\ $\pi=\pi_E\otimes\pi_t$, and $\xi_t$ is absent when the load is deterministic. Assume that a surface load $t(\cdot,\xi_t)\in L^2(\Gamma_N)^d$ is applied on $\Gamma_N$ and is uniformly bounded in $\xi_t$.

A phase field $\phi:D\to[0,1]$ is introduced to denote a design of the structure. With the SIMP interpolation $\rho_p(\phi)=\rho_{\min}+(1-\rho_{\min})\phi^{p}$, where $0<\rho_{\min}\ll1$ is a lower bound and $p\ge1$ is the penalization exponent (typically $p=3$), and a random Young's modulus field $E(x,\xi_E)\ge E_{\min}>0$, the elasticity tensor is $\mathbb C_\phi(x,\xi_E)=\rho_p(\phi(x))E(x,\xi_E)\mathbb C_0$. Here $\mathbb C_0$ is an isotropic elasticity tensor with unit Young's modulus, defined by
\begin{equation}
\mathbb C_0\varepsilon=\lambda_0\operatorname{tr}(\varepsilon)I+2\mu_0\varepsilon,
\label{eq:C0}
\end{equation}
where $\varepsilon=\varepsilon(u)$ is a strain tensor with $u$ being a displacement of the structure, $I\in\mathbb{R}^{d\times d}$ is an identity, $\operatorname{tr}(\cdot)$ denotes the trace, and the corresponding Lam\'e constants are
\[
\lambda_0=\frac{\nu}{(1+\nu)(1-2\nu)},\qquad \mu_0=\frac{1}{2(1+\nu)},
\]
with Poisson ratio $\nu\in(0,\frac12)$. For each $\xi$, the displacement $u(\cdot,\xi):D\to\R^d$ solves
\begin{equation}
\left\{
\begin{aligned}
-\nabla\cdot\bigl(\mathbb C_\phi(\cdot,\xi_E)\varepsilon(u)\bigr)&=0 &&\text{in } D,\\
u&=0 &&\text{on }\Gamma_D,\\
\mathbb C_\phi(\cdot,\xi_E)\varepsilon(u)\,n&=t(\cdot,\xi_t) &&\text{on }\Gamma_N,\\
\mathbb C_\phi(\cdot,\xi_E)\varepsilon(u)\,n&=0 &&\text{on }\Gamma_0,
\end{aligned}
\right.
\label{eq:state}
\end{equation}
where $n$ is an outward unit normal, $\mathbb C_\phi(\cdot,\xi_E)\varepsilon(u)$ denotes the stress tensor, and the strain tensor reads as $\varepsilon(u)=\frac12(\nabla u+\nabla u^{\top})$. The compliance of the structure is defined as
\[
C(\phi,\xi)=\int_{\Gamma_N}t(\cdot,\xi_t)\cdot u(\cdot,\xi)\dd s.
\]

\subsection{Robust topology optimization}

For $f\in L^2(\Xi,\pi)$, we write the mean $\langle f\rangle_\pi=\E_\pi[f]=\int_\Xi f\,\mathrm d\pi$ and the standard deviation $\sigma_\pi(f)=\langle(f-\langle f\rangle_\pi)^2\rangle_\pi^{1/2}$. The robust objective is
\begin{equation}
J_\eta(\phi)=\frac{\mu_C}{c_1}+\eta\,\frac{\seps(\sigma_C)}{c_2},
\label{eq:J}
\end{equation}
where $\mu_C=\langle C\rangle_\pi$ and $\sigma_C=\sigma_\pi(C)$ are the mean and standard deviation of the compliance, respectively and
\[
\seps(\sigma)=\sqrt{\sigma^2+\tau^2},
\]
with {$\tau=10^{-3}c_2$} and constant $\eta\ge0$. The standard deviation is penalized rather than the variance because it has the units of the mean. Since $\sigma_C$ is not differentiable with respect to the compliances when they all coincide, e.g., for the deterministic design, the small constant $\tau$ makes the penalty differentiable while changing its value by at most $\tau$. The constants $c_1,c_2>0$ are respectively the mean and standard deviation of the compliance of the uniform initial design $\phi\equiv1/2$, computed once per benchmark by FE and used unchanged by both methods for every sample size and weight. They make the two terms dimensionless, so that $\eta$ has a comparable meaning across problems.

The optimization problem is
\begin{equation}
\min_{\phi}\ J_\eta(\phi)\quad\text{s.t.}\quad
\begin{cases}
{\rm Find}\ u(\cdot,\xi)\in V \text{ such that} \\a_\phi(u(\cdot,\xi),v;\xi)=\ell(v;\xi)\quad \forall v\in V,\ \text{for $\pi$-a.e. } \xi\in\Xi,\\[2pt]
\displaystyle\int_D\phi\dd x=\Vf|D|,\qquad 0\le\phi\le1,
\end{cases}
\label{eq:rto}
\end{equation}
where $\Vf\in(0,1)$ is a prescribed volume fraction, $|D|$ denotes the volume of $D$, and $V=\{v\in H^1(D)^d:\ v=0\ \text{on}\ \Gamma_D\}$, and the bilinear form $a_\phi$ and the linear form $\ell$ are given by
\begin{equation}
a_\phi(u,v;\xi)=\int_D \mathbb C_\phi(x,\xi_E)\varepsilon(u):\varepsilon(v)\dd x,
\qquad
\ell(v;\xi)=\int_{\Gamma_N} t(\cdot,\xi_t)\cdot v\dd s.
\label{eq:forms}
\end{equation}
The first constraint in \eqref{eq:rto} is the weak form of \eqref{eq:state}, and the compliance can equivalently be written as $C(\phi,\xi)=\ell(u;\xi)=a_\phi(u,u;\xi)$. Since $\rho_p\ge\rho_{\min}>0$ and $E\ge E_{\min}>0$, the bilinear form is coercive uniformly in $\xi$, so that the state is well defined and $C(\phi,\xi)$ is uniformly bounded; for each $\xi$, $C(\phi,\xi)$ is also continuous with respect to $\phi$, since $E(\cdot,\xi_E)\in L^\infty(D)$.

\subsection{State and design updates}
\label{sec:continuous}

We approach problem \eqref{eq:rto} by alternating between a state update at a fixed design and a design update at a fixed sensitivity. We first state both updates with exact expectations; Section~\ref{sec:method} approximates them by sampling and neural networks.

\emph{State update.} For the current design $\phi_n$, consider the expected potential energy
\begin{equation}
\mathcal E_{\phi_n}(v)=\int_\Xi\Bigl[\tfrac12 a_{\phi_n}(v_\xi,v_\xi;\xi)-\ell(v_\xi;\xi)\Bigr]\mathrm d\pi(\xi),\qquad v_\xi=v(\cdot,\xi),
\label{eq:Epot}
\end{equation}
over fields with $v_\xi\in V$ for $\pi$-a.e.\ $\xi$ and finite expected strain energy. If $u$ is the state of \eqref{eq:rto} at $\phi_n$, the weak form gives $\mathcal E_{\phi_n}(v)-\mathcal E_{\phi_n}(u)=\frac12\int_\Xi a_{\phi_n}(v_\xi-u_\xi,v_\xi-u_\xi;\xi)\,\mathrm d\pi(\xi)\ge0$, so $u$ is the unique minimizer of \eqref{eq:Epot}.

\emph{Design update.} We relax the volume constraint by a penalty and add the phase-field regularization,
\begin{equation}
R(\psi)=\lambda_v\Bigl(\int_D\psi\dd x-\Vf|D|\Bigr)^2+\beta_{\rm GL}\int_D\Bigl[\frac{\gamma}{2}|\nabla\psi|^2+\frac{\psi^2(1-\psi)^2}{4\gamma}\Bigr]\dd x,
\label{eq:R}
\end{equation}
where $\lambda_v>0$ is the volume-penalty weight, $\beta_{\rm GL}>0$ the weight of the Ginzburg--Landau energy and $\gamma>0$ the interface width. Linearizing only $J_\eta$ at $\phi_n$ and keeping $R$ unchanged gives, up to a constant, the design loss
\begin{equation}
\mathcal Q_n(\psi)=\chi_n\int_D g_{\eta,n}\,\psi\dd x+R(\psi),
\label{eq:Qn}
\end{equation}
where $g_{\eta,n}$ is the sensitivity field, $DJ_\eta(\phi_n)[h]=\int_D g_{\eta,n}h\dd x$ (cf.\ Proposition~\ref{prop:sens}), and $\chi_n>0$ is a scaling fixed within the iteration (Section~\ref{sec:sensupd}). Each iteration thus needs only the states $u_{\phi_n}$ and the sensitivity $g_{\eta,n}$ at the current design; $g_{\eta,n}$ is recomputed after every design update.

\section{Neural approximation of the state and design updates}
\label{sec:method}

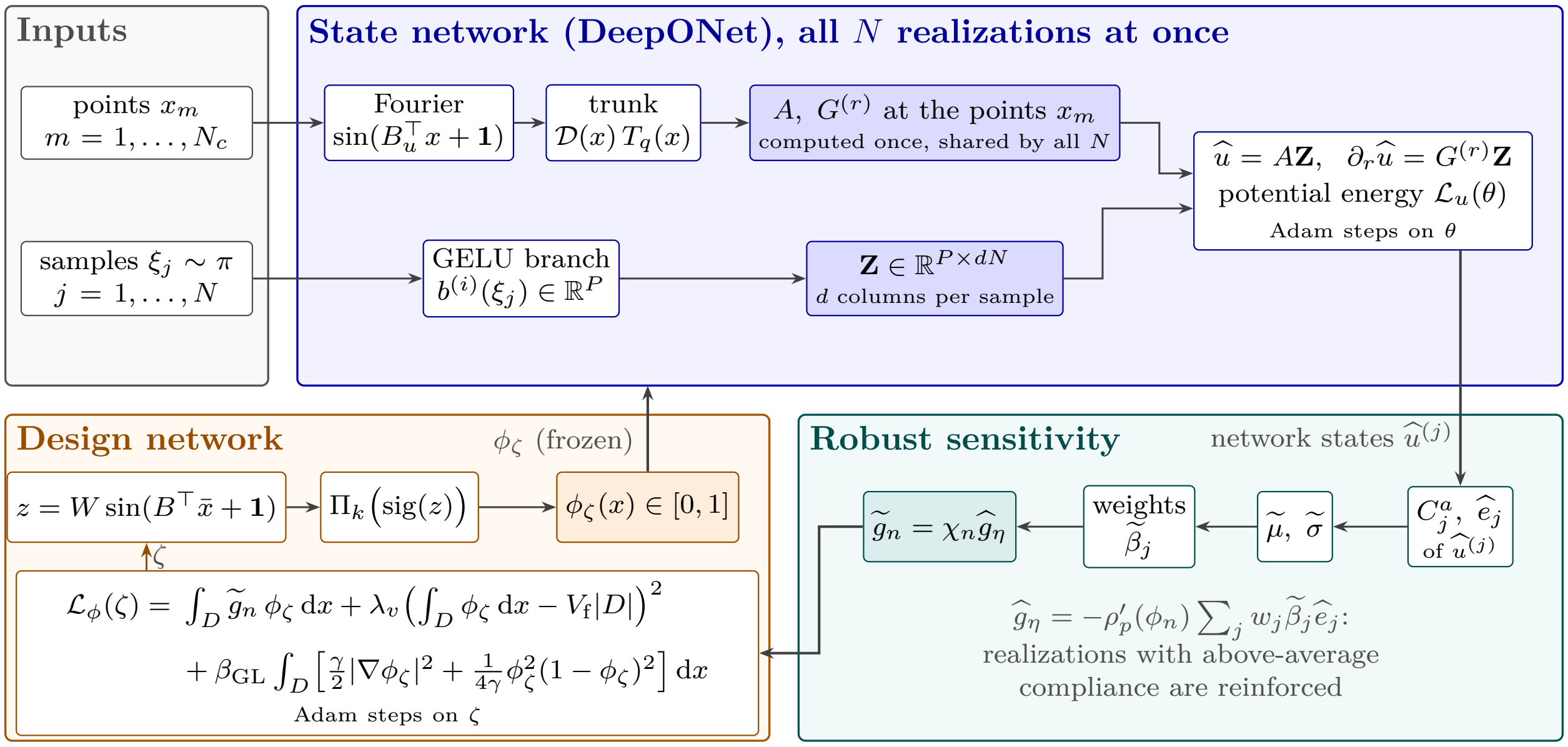
\begin{figure}[!htbp]
\centering
\resizebox{\textwidth}{!}{%
\begin{tikzpicture}[
  font=\scriptsize, >={Stealth[length=1.5mm]},
  panel/.style={draw=#1!65!black, rounded corners=2pt, line width=0.6pt, fill=#1!5},
  ptitle/.style={font=\footnotesize\bfseries, text=#1!60!black, anchor=north west, inner sep=3pt},
  blk/.style={draw=#1!60!black, fill=white, rounded corners=1.5pt, align=center, inner sep=2.5pt, minimum height=0.72cm},
  key/.style={blk=#1, fill=#1!14},
  arr/.style={->, line width=0.55pt, draw=black!75},
  lab/.style={font=\scriptsize, text=black!70, align=center, inner sep=1.5pt}
]
\draw[panel=gray]   (0,4.3)    rectangle (2.7,8.2);
\draw[panel=blue]   (3.0,4.3)  rectangle (16.0,8.2);
\draw[panel=orange] (0,0.65)   rectangle (7.85,4.0);
\draw[panel=teal]   (8.15,0.65) rectangle (16.0,4.0);
\node[ptitle=gray]   at (0,8.2)    {Inputs};
\node[ptitle=blue]   at (3.0,8.2)  {State network (DeepONet), all $N$ realizations at once};
\node[ptitle=orange] at (0,4.0)    {Design network};
\node[ptitle=teal]   at (8.15,4.0) {Robust sensitivity};
\node[blk=gray, text width=2.2cm] (xc) at (1.35,7.0) {points $x_m$\\ $m=1,\dots,N_c$};
\node[blk=gray, text width=2.2cm] (xi) at (1.35,5.4) {samples $\xi_j\sim\pi$\\ $j=1,\dots,N$};
\node[blk=blue] (tf) at (4.25,7.0) {Fourier\\ {$\sin(B_u^{\top}x+\mathbf 1)$}};
\node[blk=blue] (tt) at (6.35,7.0) {trunk\\ $\mathcal D(x)\,T_q(x)$};
\node[key=blue]  (ta) at (9.55,7.0) {$A,\ G^{(r)}$ at the points $x_m$\\[-1pt]{\tiny computed once, shared by all $N$}};
\node[blk=blue] (bm) at (5.3,5.4) {GELU branch\\ $b^{(i)}(\xi_j)\in\R^{P}$};
\node[key=blue]  (bz) at (9.55,5.4) {$\mathbf Z\in\R^{P\times dN}$\\[-1pt]{\tiny $d$ columns per sample}};
\node[blk=blue, text width=3.3cm] (lu) at (13.95,6.3)
  {$\widehat u=A\mathbf Z,\ \ \partial_r\widehat u=G^{(r)}\mathbf Z$\\[1pt] potential energy $\mathcal L_u(\theta)$\\[1pt]
   {\tiny Adam steps on $\theta$}};
\draw[arr] (xc) -- (tf); \draw[arr] (tf) -- (tt); \draw[arr] (tt) -- (ta);
\draw[arr] (xi) -- (bm); \draw[arr] (bm) -- (bz);
\draw[arr] (ta.east) -- ++(0.4,0) |- ([yshift=0.18cm]lu.west);
\draw[arr] (bz.east) -- ++(0.4,0) |- ([yshift=-0.18cm]lu.west);
\node[blk=teal] (cj) at (14.95,2.85) {$C_j^a,\ \widehat e_j$\\[-1pt]{\tiny of $\widehat u^{(j)}$}};
\node[blk=teal] (ms) at (13.25,2.85) {$\widetilde\mu,\ \widetilde\sigma$};
\node[blk=teal] (be) at (11.65,2.85) {weights\\ $\widetilde\beta_j$};
\node[key=teal]  (gt) at (9.6,2.85) {$\widetilde g_n=\chi_n\widehat g_\eta$};
\draw[arr] (cj) -- (ms); \draw[arr] (ms) -- (be); \draw[arr] (be) -- (gt);
\node[lab, text width=7.5cm] at (12.08,1.6)
  {\mbox{$\widehat g_\eta=-\rho_p'(\phi_n)\sum_j w_j\widetilde\beta_j\widehat e_j$:}\\ realizations with above-average compliance are reinforced};
\node[blk=orange] (dx) at (1.45,3.05) {$z=W\sin(B^{\top}\bar x+\mathbf 1)$};
\node[blk=orange] (dp) at (4.05,3.05) {$\Pi_k\bigl(\mathrm{sig}(z)\bigr)$};
\node[key=orange] (ph) at (6.6,3.05) {$\phi_\zeta(x)\in[0,1]$};
\node[blk=orange, text width=7.45cm, inner ysep=3pt] (lp) at (3.925,1.55)
  {$\begin{aligned}
   \mathcal L_\phi(\zeta)={}&\textstyle\int_D\widetilde g_n\,\phi_\zeta\,\mathrm dx+\lambda_v\bigl(\int_D\phi_\zeta\,\mathrm dx-V_{\rm f}|D|\bigr)^2\\[3pt]
   &\textstyle+\beta_{\rm GL}\int_D\bigl[\tfrac{\gamma}{2}|\nabla\phi_\zeta|^2+\tfrac{1}{4\gamma}\phi_\zeta^2(1-\phi_\zeta)^2\bigr]\,\mathrm dx
   \end{aligned}$\\[3pt]
   {\tiny Adam steps on $\zeta$}};
\draw[arr] (dx) -- (dp); \draw[arr] (dp) -- (ph);
\draw[arr, draw=orange!60!black] (lp.north-|dx) -- (dx.south) node[midway, right, lab] {$\zeta$};
\draw[arr, line width=0.75pt] (cj.north|-lu.south) -- (cj.north) node[pos=0.78, left, lab] {network states $\widehat u^{(j)}$};
\draw[arr, line width=0.75pt] (gt.west) -- ++(-0.45,0) |- (lp.east);
\draw[arr, line width=0.75pt] (ph.north) -- (ph.north|-0,4.3);
\node[lab, anchor=east] at ([xshift=-0.08cm,yshift=0.3cm]ph.north) {$\phi_\zeta$ (frozen)};
\end{tikzpicture}}
\caption{Data flow of DeepONet-RTO within one outer iteration. The trunk quantities $A$ and $G^{(r)}$ are computed once at the collocation points and shared by all $N$ realizations, whose branch coefficients form $\mathbf Z$; the network states give the robust weights and the sensitivity, which drives the update of the design network.}
\label{fig:framework}
\end{figure}

This section approximates the two updates of Section~\ref{sec:continuous} at each outer iteration $n$. We write $\phi_n=\phi_{\zeta_n}$ for the current design and $\phi_\zeta$ for a candidate of the same design network. The state update replaces the expected potential energy \eqref{eq:Epot} by its sample average $\mathcal L_u$ in \eqref{eq:Lu}, minimized over the DeepONet parameters at fixed $\phi_n$; the design update replaces $\mathcal Q_n$ in \eqref{eq:Qn} by $\mathcal L_\phi$ in \eqref{eq:Lphi}, built from the predicted states and minimized over $\zeta$. Fig.~\ref{fig:framework} shows how the design network (Section~\ref{sec:design}), the DeepONet state (Section~\ref{sec:state}) and the robust sensitivity (Section~\ref{sec:sensupd}) exchange data in DeepONet-RTO; the complete procedure is summarized in Section~\ref{sec:alg}.

\emph{Sampling.} In every optimization iteration, $\pi$ is replaced by the empirical measure of $N$ independent and identically distributed (i.i.d.) samples $\{\xi_j\}_{j=1}^{N}\sim\pi$ with $w_j=1/N$, drawn afresh in each iteration  and used in both updates; we call $N$ the sample size. We write $\avg{f}=\sum_jw_jf(\xi_j)$ and $\sw(f)=\avg{(f-\avg{f})^2}^{1/2}$ for the sample mean and standard deviation, and denote by
\begin{equation}
J_{\eta,w}(\phi)=\frac{\avg{C}}{c_1}+\eta\,\frac{\seps(\sw(C))}{c_2}
\label{eq:Jw}
\end{equation}
the sampled counterpart of \eqref{eq:J}. Final designs are assessed with a fixed scrambled Sobol rule~\cite{owen1997} of {$M\ge2N$ points} that is independent of the optimization samples.

We distinguish three kinds of designs. A \emph{deterministic design} uses only the nominal input $\bar\xi$, the mean of the random parameters, so that $N=1$ and the standard deviation vanishes during training. A \emph{risk-neutral design} ($\eta=0$) minimizes the mean compliance over random samples, and a \emph{robust design} ($\eta>0$) additionally penalizes its standard deviation. All designs are assessed under the same random inputs.

\subsection{Neural design representation}
\label{sec:design}

Both methods, DeepONet-RTO and FEM-RTO, use the same design network. With trainable frequencies $B\in\R^{d\times K}$ and read-out $W\in\R^{1\times K}$, the design network uses the Fourier features $\sin(B^{\top}x+\mathbf 1)$ \cite{tancik2020}, where the sine acts componentwise and $\mathbf 1=(1,\dots,1)^{\top}\in\R^K$ is a fixed phase shift. Let $\bar x=\mathcal Sx$ denote the folded coordinate defined below ($\bar x=x$ if no symmetry is imposed). The phase field is
\begin{equation}
\phi_\zeta(x)=\Pi_k\bigl(\mathrm{sig}(z(x))\bigr),\qquad z(x)=W\sin(B^{\top}\bar x+\mathbf 1),
\label{eq:design}
\end{equation}
where $z(x)$ is the output of the Fourier layer, $\zeta=(B,W)$ collects the trainable parameters of the design network, $\mathrm{sig}(z)=1/(1+e^{-z})$ is the sigmoid function, and
\[
\Pi_k(y)=\frac12+\frac{\tanh(k(y-\frac12))}{2\tanh(k/2)},\qquad y\in[0,1],
\]
is a smooth projection whose sharpness $k>0$ is a scalar parameter, constant within each optimization iteration and increased by continuation \cite{wang2011} {($\Pi_k\to\mathrm{id}$ as $k\to0$)}. The optional fold $(\mathcal Sx)_i=c_i+|x_i-c_i|$ imposes mirror symmetry of the design about $x_i=c_i$; the displacement is never symmetrized. The construction satisfies $0\le\phi_\zeta\le1$ without clipping, so the bound constraints in \eqref{eq:rto} hold for every candidate, whereas the volume is controlled by the penalty in $R$, and the zero-initialized read-out gives $\phi_\zeta\equiv1/2$. In two dimensions the frequencies are initialized on a tensor lattice with $2F$ frequencies per direction ($K=(2F)^2$); in three dimensions $K$ random directions are used. The design is continuous and can be sampled on any grid, which is how the FE counterpart transfers it to its mesh.

\subsection{DeepONet state and potential-energy training}
\label{sec:state}

At the current design $\phi=\phi_n$, the $i$th component of the displacement is represented by
\begin{equation}
\uh_{\theta,i}(x,\xi)=\mathcal D(x)\sum_{q=1}^{P}T_q(x)\,b_{q}^{(i)}(\xi),
\label{eq:don}
\end{equation}
where $i=1,\dots,d$, $P$ is the separation rank, and $T(x)=(T_1(x),\dots,T_P(x))^{\top}=W_u\sin(B_u^{\top}x+\mathbf 1)$ is a Fourier trunk with $K_u$ features, i.e.\ $B_u\in\R^{d\times K_u}$ and $W_u\in\R^{P\times K_u}$. The coefficients $b_q^{(i)}(\xi)$ are the outputs of a multilayer branch with output dimension $dP$ and Gaussian error linear unit (GELU) activations~\cite{hendrycks2016}, $\mathrm{GELU}(z)=z\,\Phi(z)$, where $\Phi$ is the standard normal cumulative distribution function. The trainable parameters are $\theta=(B_u,W_u,\Theta_{\rm br})$, where $\Theta_{\rm br}$ collects the weights and biases of the branch. {GELU is smooth, so that the predicted response depends smoothly on $\xi$, unlike with ReLU, and, unlike $\tanh$, it does not saturate for the unbounded Gaussian KL inputs; it is also used in the Fourier neural operator~\cite{li2020fno}. Spatial derivatives enter the energy only through the trunk.} The fixed factor $\mathcal D\in W^{1,\infty}(D)$ is non-negative and vanishes on $\Gamma_D$, so $\uh_\theta(\cdot,\xi)\in V$ for all $\theta,\xi$ and no boundary penalty is needed. Substituting $v=\uh_\theta$ into \eqref{eq:Epot} and replacing $\pi$ by the empirical measure of the current samples gives the state loss
\begin{equation}
\mathcal L_u(\theta)=\frac1N\sum_{j=1}^N\Bigl[\tfrac12 a_\phi(\uh^{(j)},\uh^{(j)};\xi_j)
-\ell(\uh^{(j)};\xi_j)\Bigr],
\label{eq:Lu}
\end{equation}
where $\uh^{(j)}=\uh_\theta(\cdot,\xi_j)$. In training, the domain integrals are approximated by $N_c$ uniformly resampled collocation points and boundary integrals by fixed points{; when the distinction matters, we write $\mathcal L_{u,h}$ for this discrete loss and keep $\mathcal L_u$ for the exactly integrated one}. No FE labels are used.

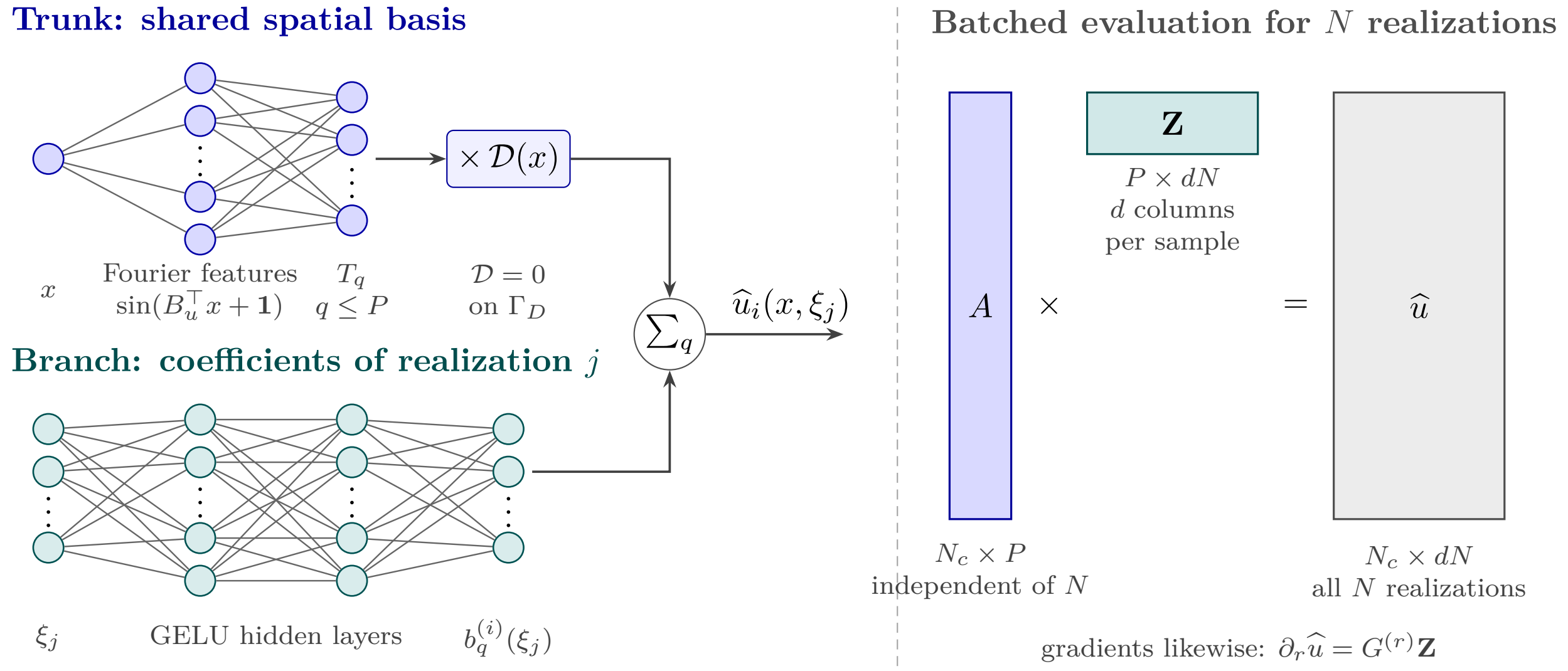
\begin{figure}[!htbp]
\centering
\begin{tikzpicture}[
  font=\footnotesize, >={Stealth[length=1.8mm]},
  neu/.style={circle, draw=#1!65!black, fill=#1!15, minimum size=0.32cm, inner sep=0pt, line width=0.5pt},
  edge/.style={draw=black!60, line width=0.45pt},
  arr/.style={->, line width=0.7pt, draw=black!75},
  lab/.style={font=\scriptsize, text=black!75, align=center, inner sep=2pt},
  ttl/.style={font=\footnotesize\bfseries, anchor=west, inner sep=0pt}
]
\node[ttl, text=blue!60!black] at (0.0,6.05) {Trunk: shared spatial basis};
\node[neu=blue] (x) at (0.4,4.6) {};
\foreach \y/\n in {5.45/f1,5.0/f2,4.2/f3,3.75/f4} \node[neu=blue] (\n) at (2.0,\y) {};
\node at (2.0,4.68) {$\vdots$};
\foreach \y/\n in {5.25/t1,4.8/t2,3.95/t3} \node[neu=blue] (\n) at (3.6,\y) {};
\node at (3.6,4.45) {$\vdots$};
\foreach \a in {f1,f2,f3,f4} \draw[edge] (x) -- (\a);
\foreach \a in {f1,f2,f3,f4} \foreach \b in {t1,t2,t3} \draw[edge] (\a) -- (\b);
\node[draw=blue!60!black, fill=blue!6, rounded corners=2pt, minimum height=0.6cm, inner sep=3pt] (dd) at (5.25,4.6) {$\times\,\mathcal D(x)$};
\draw[arr] (3.85,4.6) -- (dd);
\node[lab] at (0.4,3.2) {$x$};
\node[lab] at (2.0,3.2) {Fourier features\\ $\sin(B_u^{\top}x+\mathbf 1)$};
\node[lab] at (3.6,3.2) {$T_q$\\ $q\le P$};
\node[lab] at (5.25,3.2) {$\mathcal D=0$\\ on $\Gamma_D$};
\node[ttl, text=teal!60!black] at (0.0,2.45) {Branch: coefficients of realization $j$};
\foreach \y/\n in {1.75/i1,1.3/i2,0.5/i3} \node[neu=teal] (\n) at (0.4,\y) {};
\node at (0.4,0.98) {$\vdots$};
\foreach \y/\n in {1.85/h1,1.4/h2,0.6/h3,0.15/h4} \node[neu=teal] (\n) at (2.0,\y) {};
\node at (2.0,1.08) {$\vdots$};
\foreach \y/\n in {1.85/k1,1.4/k2,0.6/k3,0.15/k4} \node[neu=teal] (\n) at (3.6,\y) {};
\node at (3.6,1.08) {$\vdots$};
\foreach \y/\n in {1.75/o1,1.3/o2,0.5/o3} \node[neu=teal] (\n) at (5.25,\y) {};
\node at (5.25,0.98) {$\vdots$};
\foreach \a in {i1,i2,i3} \foreach \b in {h1,h2,h3,h4} \draw[edge] (\a) -- (\b);
\foreach \a in {h1,h2,h3,h4} \foreach \b in {k1,k2,k3,k4} \draw[edge] (\a) -- (\b);
\foreach \a in {k1,k2,k3,k4} \foreach \b in {o1,o2,o3} \draw[edge] (\a) -- (\b);
\node[lab] at (0.4,-0.45) {$\xi_j$};
\node[lab] at (2.8,-0.45) {GELU hidden layers};
\node[lab] at (5.25,-0.45) {$b_q^{(i)}(\xi_j)$};
\node[circle, draw=black!70, fill=white, minimum size=0.75cm, inner sep=0pt] (sum) at (6.95,2.75) {$\textstyle\sum_q$};
\draw[arr] (dd.east) -| (sum.north);
\draw[arr] (5.5,1.3) -| (sum.south);
\draw[arr] (sum.east) -- ++(1.45,0) node[pos=0.62, above=1pt, inner sep=2pt] {$\widehat u_i(x,\xi_j)$};
\draw[densely dashed, draw=black!35] (9.35,-0.75) -- (9.35,6.2);
\node[ttl, text=black!70] at (9.7,6.05) {Batched evaluation for $N$ realizations};
\fill[blue!15] (9.9,0.8) rectangle (10.55,5.3);  \draw[blue!60!black, line width=0.6pt] (9.9,0.8) rectangle (10.55,5.3);
\node at (10.225,3.05) {$A$};
\node at (10.95,3.05) {$\times$};
\fill[teal!18] (11.35,4.65) rectangle (13.15,5.3); \draw[teal!60!black, line width=0.6pt] (11.35,4.65) rectangle (13.15,5.3);
\node at (12.25,4.975) {$\mathbf Z$};
\node at (13.55,3.05) {$=$};
\fill[gray!15] (13.95,0.8) rectangle (15.75,5.3); \draw[gray!60!black, line width=0.6pt] (13.95,0.8) rectangle (15.75,5.3);
\node at (14.85,3.05) {$\widehat u$};
\node[lab] at (10.225,0.25) {$N_c\times P$\\ independent of $N$};
\node[lab] at (12.25,4.05) {$P\times dN$\\ $d$ columns\\ per sample};
\node[lab] at (14.85,0.25) {$N_c\times dN$\\ all $N$ realizations};
\node[lab] at (12.95,-0.55) {gradients likewise: $\partial_r\widehat u=G^{(r)}\mathbf Z$};
\end{tikzpicture}
\caption{DeepONet state network, Eqs.~\eqref{eq:don}--\eqref{eq:dtrunk}. Left: the trunk maps $x$ through trainable Fourier features to the basis functions $T_q$, multiplied by the boundary factor $\mathcal D$; the GELU branch maps a realization $\xi_j$ to the coefficients $b_q^{(i)}(\xi_j)$. Right: on the $N_c$ collocation points, the displacements of all $N$ realizations are one matrix product $A\mathbf Z$; the trunk part $A$ (and $G^{(r)}$) is evaluated once per inner step, and only $\mathbf Z$ depends on the samples.}
\label{fig:deeponet}
\end{figure}

\emph{Vectorized spatial derivatives.} Let $A_{mq}=\mathcal D(x_m)T_q(x_m)$ and $G^{(r)}_{mq}=\partial_r(\mathcal DT_q)(x_m)$, $m=1,\dots,N_c$, the latter evaluated analytically:
\begin{equation}
\partial_r(\mathcal D T_q)=(\partial_r\mathcal D)T_q+\mathcal D\sum_{l=1}^{K_u}
(W_u)_{ql}(B_u)_{rl}\cos\bigl(B_{u,:l}^{\top}x+1\bigr).
\label{eq:dtrunk}
\end{equation}
Here $r=1,\dots,d$, $\partial_r=\partial/\partial x_r$, and $B_{u,:l}$ denotes the $l$th column of $B_u$.
Let {$\mathbf Z$}$\in\R^{P\times dN}$ be the branch matrix whose column associated with realization $j$ and component $i$ contains the coefficients $(b_1^{(i)}(\xi_j),\dots,b_P^{(i)}(\xi_j))^{\top}$, i.e.\ $\mathbf Z_{q,(i,j)}=b_q^{(i)}(\xi_j)$. Then all displacements and displacement gradients of the $N$ realizations are the products $A\mathbf Z$ and $G^{(r)}\mathbf Z$. The trunk and its derivatives are computed {once per inner step}, independently of $N$; only the branch evaluation, the contraction with $\mathbf Z$ and the pointwise strain-energy evaluation scale with $N$. Automatic differentiation is still used for the parameter gradients of \eqref{eq:Lu}. The analytic derivative changes the implementation cost, not the represented field. Fig.~\ref{fig:deeponet} illustrates the architecture and this batched evaluation.

\emph{Inner iteration.} In each iteration, the state network is updated by Adam \cite{kingma2015} on $\mathcal L_{u,h}$ for at least $n_{\min}$ and at most $n_{\max}$ steps, and is stopped earlier once the energy-balance indicator
\begin{equation}
r_{\rm eb}=\Bigl(\frac{\overline{C^{a}}-\overline{C^{\ell}}}{\overline{C^{a}}}\Bigr)^2
\label{eq:reb}
\end{equation}
falls below $r_{\rm tol}$, where $C^a_j=a_\phi(\uh^{(j)},\uh^{(j)};\xi_j)$, $C^\ell_j=\ell(\uh^{(j)};\xi_j)$, and bars denote sample means. Both values equal $C_j$ for the exact state; the design update uses $C^a_j$. Lemma~\ref{lem:energy} below shows that $r_{\rm eb}$ is a consistency monitor, not an error estimate.

\subsection{Robust sensitivity and design update}
\label{sec:sensupd}

We first give the sensitivity of the sampled objective for exact states, keeping $\phi=\phi_n$ and suppressing the index $n$, and then insert the network states.

\begin{proposition}[First variation of $J_{\eta,w}$]
\label{prop:sens}
The first variation of the sampled objective \eqref{eq:Jw} in a direction $h\in L^\infty(D)$ is $DJ_{\eta,w}(\phi)[h]$$=\int_Dg_\eta h\dd x$, with the sensitivity field
\begin{equation}
g_\eta(x)=-\rho_p'(\phi(x))\sum_{j}w_j\,\beta_j\, e_j(x),
\label{eq:sens}
\end{equation}
where $e_j(x)=E(x,\xi_{E,j})\,\mathbb C_0\varepsilon(u_j):\varepsilon(u_j)$ is the unit-density strain-energy density of the exact state $u_j=u(\cdot,\xi_j)$, $\xi_{E,j}$ is the material part of $\xi_j$, and the robust weight is
\begin{equation}
\beta_j=\frac1{c_1}+\frac{\eta}{c_2}\,\frac{C_j-\mu_C}{\seps(\sigma_C)}
\label{eq:weights}
\end{equation}
with $C_j=a_\phi(u_j,u_j;\xi_j)$.
\end{proposition}

\begin{proof}
Compliance is self-adjoint, so $\delta C_j/\delta\phi=-\rho_p'(\phi)e_j$ \cite{bendsoe2003}. Then $\delta\mu_C=\avg{\delta C}$ and, using $\avg{C-\mu_C}=0$, we have \[\delta(\sigma_C^2)=2\avg{(C-\mu_C)\delta C}.\] Since $\seps'(\sigma)=\sigma/\seps(\sigma)$, \[\delta\seps(\sigma_C)=\avg{(C-\mu_C)\delta C}/\seps(\sigma_C),\] which is also valid at $\sigma_C=0$. Collecting the terms gives \eqref{eq:sens} and \eqref{eq:weights}.
\end{proof}

The weights $\beta_j$ are affine in the normalized deviations $(C_j-\mu_C)/\seps(\sigma_C)$: realizations with above-average compliance are reinforced, and for $\eta>0$ a sufficiently low compliance may even give a negative weight. The continuous counterpart of \eqref{eq:sens}, with $\langle\cdot\rangle_w$ replaced by $\langle\cdot\rangle_\pi$, is the field $g_{\eta,n}$ in \eqref{eq:Qn}.

\begin{remark}[Inexact sensitivity]
\label{rem:inexact}
Proposition \ref{prop:sens} gives the sensitivity for exact states. In DeepONet-RTO, the exact states \(u_j\) are replaced by the network predictions \(\uh^{(j)}\), giving the densities $\widehat e_j$, and the corresponding compliances $C_j^a$ are used to compute $\widetilde\mu=\avg{C^a}$, $\widetilde\sigma=\sw(C^a)$ and the weights \(\widetilde\beta_j\). Substituting these quantities into \eqref{eq:sens}--\eqref{eq:weights} yields an approximate sensitivity $\widehat g_\eta=-\rho_p'(\phi_n)\sum_jw_j\widetilde\beta_j\widehat e_j$ of the true reduced gradient.
Importantly, \(\widehat g_\eta\) is not the derivative of the surrogate objective with respect to \(\phi\) when the network parameters \(\theta\) are frozen. Indeed, the derivative of \(a_\phi(\uh,\uh;\xi)\) in this case is \(+\rho_p'(\phi)\widehat e\), rather than the negative sensitivity in \eqref{eq:sens}. Instead, the proposed sensitivity retains the reduced-gradient structure of the exact PDE-constrained problem while approximating its states and sample weights. Corollary~\ref{cor:sens} provides an error bound in terms of the state loss, and Section~\ref{sec:frozen} assesses the approximation numerically.
\end{remark}

The sensitivity is rescaled to the magnitude of the mean term, $\widetilde g_n=\chi_n\widehat g_\eta$, where
\begin{equation}
\chi_n=\frac{\bigl\langle|\textstyle\sum_jw_j\widehat e_j|\bigr\rangle_x}{\langle|\sum_jw_j\widetilde\beta_j\widehat e_j|\rangle_x+\varepsilon},
\label{eq:chi}
\end{equation}
with $\langle\cdot\rangle_x$ the collocation mean and $\varepsilon$ a small constant. Since $\chi_n>0$, the direction is unchanged, and since Adam is nearly invariant to a positive scaling of the loss, $\chi_n$ mainly fixes the balance between the compliance term and $R$ in \eqref{eq:Lphi} across $\eta$, $c_1$ and $c_2$; for $\eta=0$ the mean sensitivity is recovered up to $\varepsilon$. Substituting $\psi=\phi_\zeta$ in \eqref{eq:Qn} and replacing $\chi_ng_{\eta,n}$ by $\widetilde g_n$, the design network performs $N_\phi(n)$ Adam steps on
\begin{equation}
\mathcal L_\phi(\zeta)=\int_D\widetilde g_n\,\phi_\zeta\dd x+R(\phi_\zeta),
\label{eq:Lphi}
\end{equation}
where $N_\phi(n)$ is the number of design steps in iteration $n$ and $R$ is the volume penalty and Ginzburg--Landau energy in \eqref{eq:R}. Only the coefficient $\widetilde g_n$, evaluated together with $\rho_p'$ at the design and states at the start of iteration $n$, is kept fixed; $\phi_\zeta$ and both terms of $R$ are differentiated at every design step. The Ginzburg--Landau term~\cite{takezawa2010} suppresses oscillations and favours near-binary fields; the quadratic volume penalty is continued.

The computation thus addresses the phase-field regularized counterpart of \eqref{eq:rto}, with a volume penalty; since $\chi_n$, the SIMP exponent, the projection and $\eta$ vary with $n$, the method is a heuristic alternating scheme, for which we claim neither equivalence to gradient descent on a fixed objective nor convergence.

\subsection{Algorithm and finite-element reference method}
\label{sec:alg}

\begin{figure}[!htbp]
\centering
\begin{tikzpicture}[
  font=\small, >={Stealth[length=1.7mm]},
  fstep/.style={draw=blue!45!black, fill=white, line width=0.6pt, text width=8.8cm,
    align=left, inner ysep=4pt, inner xsep=5pt, minimum height=0.95cm},
  nbox/.style={draw=blue!45!black, fill=blue!9, line width=0.6pt, inner sep=0pt},
  num/.style={font=\normalsize\bfseries, text=blue!45!black},
  dec/.style={diamond, aspect=4.2, draw=teal!70!black, fill=teal!8, line width=0.6pt,
    inner sep=2pt, font=\small, text=teal!50!black, align=center},
  fcap/.style={rounded rectangle, draw=blue!45!black, fill=blue!45!black, text=white,
    font=\small\bfseries, minimum width=1.6cm, minimum height=0.55cm},
  arr/.style={->, line width=0.7pt, draw=black!70},
  ans/.style={font=\scriptsize, text=teal!50!black},
  node distance=3.2mm
]
\node[fcap] (start) {Start};
\node[fstep, below=of start] (s1) {\textbf{Sample the inputs.} Draw $N_c$ collocation points and $N$ samples $\xi_j\sim\pi$.};
\node[fstep, below=of s1] (s2) {\textbf{Update the DeepONet.} With $\phi_\zeta$ fixed, evaluate all $N$ states with the shared trunk and take one Adam step on $\mathcal L_u(\theta)$.};
\node[dec, below=of s2] (d1) {Stopping rule met?};
\node[fstep, below=4.5mm of d1] (s3) {\textbf{Compute the robust sensitivity.} From the \mbox{compliances} $C_j^a$, obtain $\widetilde\mu$, $\widetilde\sigma$, $\widetilde\beta_j$ and $\widetilde g_n$.};
\node[fstep, below=of s3] (s4) {\textbf{Update the design network.} With $\widetilde g_n$ fixed, take $N_\phi(n)$ Adam steps on $\mathcal L_\phi(\zeta)$.};
\node[dec, below=of s4] (d2) {$n=N_{\rm out}$?};
\node[fstep, below=4.5mm of d2] (s5) {\textbf{Assess the final design.} Independent FE analysis at $M$ Sobol points gives $\mu_C$, $\sigma_C$ and $J_\eta$.};
\node[fcap, below=of s5] (end) {End};
\foreach \s/\n in {s1/1,s2/2,s3/3,s4/4,s5/5}{
  \node[nbox, fit={([xshift=-8mm]\s.north west)(\s.south west)}] (n\s) {};
  \node[num] at (n\s.center) {\n};}
\foreach \a/\b in {start/s1,s1/s2,s2/d1,s3/s4,s4/d2,s5/end} \draw[arr] (\a) -- (\b);
\draw[arr] (d1) -- node[ans, right=2pt] {yes} (s3);
\draw[arr] (d2) -- node[ans, right=2pt] {yes} (s5);
\draw[arr, draw=teal!60!black, rounded corners=2pt] (d1.east) -- node[ans, above] {no} ([xshift=6mm]s2.east|-d1.east) |- (s2.east);
\draw[arr, draw=teal!60!black, rounded corners=2pt] (d2.west) -- node[ans, above] {no, $n\gets n+1$} ([xshift=-6mm]ns1.west|-d2.west) |- (ns1.west);
\end{tikzpicture}
\caption{Flowchart of DeepONet-RTO. FEM-RTO differs only in steps 2 and 3, which are replaced by per-sample FE solves and the exact discrete sensitivity.}
\label{fig:alg}
\end{figure}
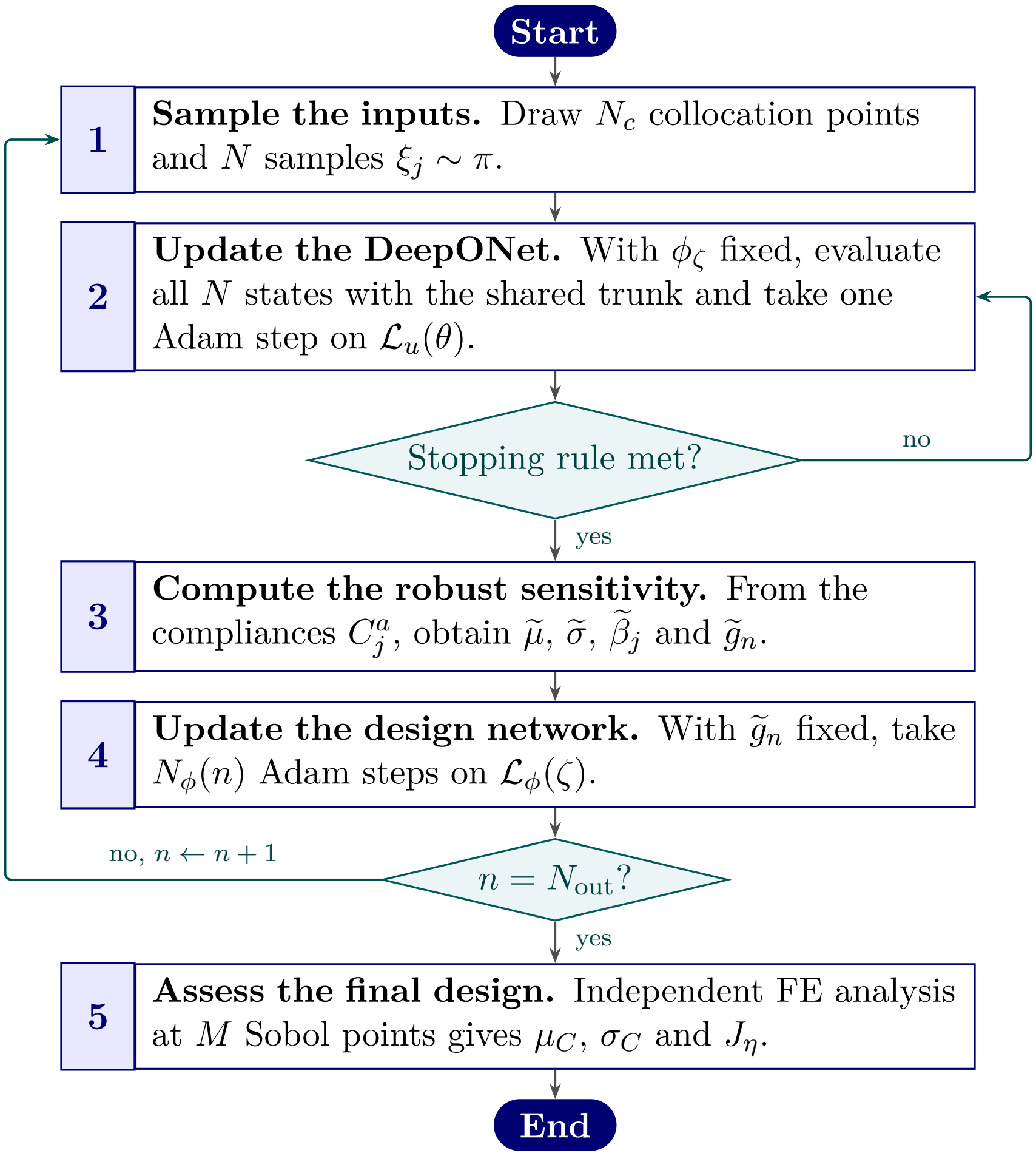

Fig.~\ref{fig:alg} summarizes DeepONet-RTO. Before the first iteration, $\theta$ is pre-trained on \eqref{eq:Lu} at the initial design $\phi\equiv1/2$ with random samples until $r_{\rm eb}<r_{\rm tol}$ or a step limit is reached. Each of the $N_{\rm out}$ outer iterations consists of a state block and a design block. In the state block, the DeepONet is updated for all $N$ realizations at once: the trunk and its analytic derivatives are evaluated once per inner step and shared by all realizations, so only the branch coefficients depend on the samples. In the design block, the robust sensitivity is assembled from the current network states and kept fixed, and the design network is updated. Parameters under continuation, such as $\eta$, $p$, $k$ and $\lambda_v$, take their values at iteration $n$. No FE solve is needed during the optimization; FE analysis is used only to compute $c_1,c_2$ beforehand and for the final, independent assessment.

\emph{Reference method and fairness of the comparison.} The reference method, FEM-RTO, is obtained from Fig.~\ref{fig:alg} by replacing steps 2 and 3, together with the pre-training of the DeepONet, with an FE computation of the states and the sensitivity. For each realization, the system of P1 finite elements on a fixed mesh is assembled for the current design, solved by a sparse direct solver (cuDSS~\cite{cudss}), and the exact discrete sensitivity of $J_{\eta,w}$ is mapped back to the network parameters $\zeta$ by automatic differentiation; the FE states also replace the network states in \eqref{eq:chi}. Assembly, factorization, solution and sensitivity evaluation run on the GPU, and the realizations are processed in parallel, eight at a time, which is the most efficient setting found for the GPU used here; statistics and sensitivities are formed only after all $N$ states are available. Everything else is identical in the two methods: the design network and its initialization, the objective with the same $c_1,c_2$, the normalization \eqref{eq:chi}, the Ginzburg--Landau and volume terms, the continuation schedules, the number and learning rate of the design updates (except for the adjustment in case (d), Section~\ref{sec:numerics}), the sample size $N$ and the random samples themselves. Both methods run on the same type of GPU, and their computing times are measured in the same way, as the duration of the complete optimization including setup and, for DeepONet-RTO, pre-training, but excluding the final FE assessment. The final designs of both methods are assessed by the same independent FE analysis. The comparison therefore isolates the effect of replacing the FE state solver by the DeepONet.

\medskip
\begin{remark}[Cost per iteration]
\label{rem:cost}
Let \(n_{\mathrm{in}}\) denote the number of inner steps. Up to lower-order terms, the cost of one DeepONet-RTO iteration is $T_{\mathrm{NN}}\approx n_{\mathrm{in}}\left(
\kappa_{\mathrm{tr}}N_cK_uP+
\kappa_bN_cd^2PN
\right),$ where \(N_c\) is the number of collocation points, \(K_u\) the number of trunk Fourier features, \(P\) the separation rank, \(d\) the spatial dimension, and \(N\) the number of realizations. The coefficients \(\kappa_{\mathrm{tr}}\) and \(\kappa_b\) represent implementation-dependent costs of the shared trunk evaluation and sample-dependent computations, respectively. The first term is independent of \(N\), since the trunk and its derivatives are evaluated only once and shared by all realizations. The second term scales linearly with \(N\), accounting for the branch-dependent contractions and strain-energy evaluations. In contrast, the FEM-RTO cost is approximately
$
T_{\mathrm{FE}}\approx \left\lceil\frac{N}{N_b}\right\rceil T_{N_b}
$
where $N_b$ is the number of realizations processed in parallel per batch, and $T_{N_b}$ is the corresponding computational time for assembly, factorization, solution and sensitivity evaluation. Thus, the neural cost depends only weakly on $N$ before GPU saturation, whereas the FE cost remains approximately proportional to $N$; the observed wall times also depend on the GPU utilization and the number of inner steps.
\end{remark}

\section{Error analysis}
\label{sec:analysis}

This section concerns one outer iteration, at a fixed design and on a fixed set of realizations. We relate the state loss \eqref{eq:Lu} to the energy error of the network states and then trace the compliance errors through the robust objective, the weights \eqref{eq:weights} and the sensitivity \eqref{eq:sens}. Approximate states are compared with the exact states for the same inputs; the bounds exclude Monte Carlo and collocation errors and do not estimate the distance between final designs.

For fixed $\phi$ and $\xi$, we write $a=a_\phi(\cdot,\cdot;\xi)$, $\ell=\ell(\cdot;\xi)$ and $\|v\|_a^2=a(v,v)$. Let $u\in V$ be the exact state, $\uh\in V$ an arbitrary approximation and $e=u-\uh$, and set $C=a(u,u)$, $C^a=a(\uh,\uh)$ and $C^\ell=\ell(\uh)$.

\begin{lemma}[Energy identities]
\label{lem:energy}
The following relations hold:
\begin{align}
\|e\|_a^2 &= C^a-2C^\ell+C = 2\bigl[\Pi(\uh)-\Pi(u)\bigr], \label{eq:ei}\\
|C-C^\ell| &\leq \sqrt C\,\|e\|_a, \qquad |C^a-C| \leq \|e\|_a^2+2\sqrt C\,\|e\|_a, \label{eq:eb}
\end{align}
where $\Pi(v)=\tfrac12a(v,v)-\ell(v)$ is the potential energy. If $\uh$ is the Galerkin projection of $u$ onto a closed subspace $W\subset V$, then $C^a=C^\ell$ and $C-C^a=\|e\|_a^2\geq0$.
\end{lemma}

\begin{proof}
The identity \eqref{eq:ei} follows by expanding $a(e,e)$ and using $a(u,\uh)=\ell(\uh)$. The bounds in \eqref{eq:eb} follow from Cauchy--Schwarz in $\|\cdot\|_a$. For the Galerkin projection, taking $v=\uh$ in $a(\uh,v)=\ell(v)$, $v\in W$, gives $C^a=C^\ell$; the final identity follows from \eqref{eq:ei}.
\end{proof}

By \eqref{eq:ei}, the loss \eqref{eq:Lu} and half the realization-averaged squared energy error differ by a constant independent of $\theta$, so minimizing \eqref{eq:Lu} is equivalent to minimizing this error; this is the sample counterpart of the identity for \eqref{eq:Epot} in Section~\ref{sec:continuous}. However, $r_{\rm eb}=0$ does not guarantee an accurate surrogate: it can hold for an arbitrarily poor Galerkin trial space, and errors of opposite signs may cancel in the sample means. Thus, $r_{\rm eb}$ monitors inner convergence rather than state accuracy, making independent FE assessment essential.

Let $C_j$ be the exact compliance and $\widetilde C_j=C_j+\delta_j$ the surrogate compliance on the same realizations. We write $\widetilde J_{\eta,w}$, $\widetilde\mu=\avg{\widetilde C}$, $\widetilde\sigma=\sw(\widetilde C)$ and $\widetilde\beta_j$ for \eqref{eq:Jw}, the sample mean, the sample standard deviation and \eqref{eq:weights} evaluated with $\widetilde C$ in place of $C$; in DeepONet-RTO, $\widetilde C_j=C_j^a$.

\begin{proposition}[Bias and fluctuation]
\label{prop:pert}
For any weights $w_j\geq0$ with $\sum_jw_j=1$, the following bounds hold:
\begin{equation}
|\widetilde J_{\eta,w}-J_{\eta,w}|\leq\frac{|\avg{\delta}|}{c_1}+\frac{\eta}{c_2}\,\sw(\delta),\qquad |\sw(\widetilde C)-\sw(C)|\leq\sw(\delta).
\label{eq:pert}
\end{equation}
Moreover, the robust weights defined in \eqref{eq:weights} satisfy
\begin{equation}
\avg{(\widetilde\beta-\beta)^2}^{1/2}\leq\frac{2\eta}{c_2}\,\frac{\sw(\delta)}{\seps(\sigma_C)}.
\label{eq:beta}
\end{equation}
\end{proposition}

\begin{proof}
Since $\sw$ is the weighted $\ell^2$ seminorm of the centred vector, the reverse triangle inequality gives $|\sw(\widetilde C)-\sw(C)|\leq\sw(\delta)$. Moreover, $\avg{\widetilde C}-\avg C=\avg{\delta}$ and $\seps$ is 1-Lipschitz, which yield the first bound in \eqref{eq:pert}. For \eqref{eq:beta}, write
\begin{equation*}
\widetilde\beta_j-\beta_j=\frac{\eta}{c_2}\left[\frac{\delta_j-\avg{\delta}}{\seps(\sigma_C)}+(\widetilde C_j-\widetilde\mu)\left(\frac{1}{\seps(\widetilde\sigma)}-\frac{1}{\seps(\sigma_C)}\right)\right].
\end{equation*}
The weighted root mean square of the first term in brackets is $\sw(\delta)/\seps(\sigma_C)$. For the second term, using $|\seps(\widetilde\sigma)-\seps(\sigma_C)|\leq\sw(\delta)$ and $\avg{(\widetilde C-\widetilde\mu)^2}^{1/2}=\widetilde\sigma\leq\seps(\widetilde\sigma)$, its weighted root mean square is also bounded by $\sw(\delta)/\seps(\sigma_C)$. The result follows from the triangle inequality in the weighted $\ell^2$ norm.
\end{proof}

{\begin{remark}[Standard-deviation error]
\label{cor:rel}
If $\sw(C)>0$, then
\begin{equation}
\frac{\sw(\widetilde C)}{\sw(C)}=\sqrt{1+2\varrho r+r^2},
\label{eq:sigrel}
\end{equation}
where $r=\sw(\delta)/\sw(C)$ and $\varrho$ is the weighted correlation coefficient of $C$ and $\delta$ ($\varrho=0$ by convention if $\sw(\delta)=0$). Hence the relative standard-deviation error is at most $r$, and if $\varrho=0$, it becomes $\sqrt{1+r^2}-1=\frac12r^2+O(r^4)$ for $r\ll1$.
\end{remark}
\begin{proof}Expand $\sw(C+\delta)^2=\sw(C)^2+\sw(\delta)^2+2\varrho\,\sw(C)\sw(\delta)$ and divide by $\sw(C)^2$.\end{proof}\par}

Three consequences guide the interpretation of the experiments. (i) A constant bias in the compliance affects only the mean term; the standard-deviation term and the robust weights depend on the fluctuation $\sw(\delta)$. A small mean error is therefore no evidence of an accurate standard deviation. (ii) {Increasing $\eta$ favours designs with smaller $\sigma_C$. Unless $\sw(\delta)$ decreases proportionally, the ratio $r=\sw(\delta)/\sigma_C$ of Remark~\ref{cor:rel} increases, making accurate standard-deviation prediction more demanding.} (iii) {Increasing $\eta$ amplifies the fluctuation contribution to the objective error bound \eqref{eq:pert} and to the robust-weight error bound \eqref{eq:beta}.} These statements are deterministic and hold for any weights, in particular for the optimization samples and for the assessment rule. {They compare surrogate and exact statistics on the same finite set of realizations and do not concern the Monte Carlo error of the sample statistics with respect to the moments of the random compliance.}

{Finally, the error of the sensitivity $\widehat g_\eta$ used by DeepONet-RTO (Remark~\ref{rem:inexact}) can be related to the state loss.

\begin{corollary}[Sensitivity with network states]
\label{cor:sens}
The sensitivity error satisfies
\begin{equation}
\|\widehat g_\eta-g_\eta\|_{L^1(D)}\le{R_p}\Bigl[{\max_j|\widetilde\beta_j|\,\bar\Delta\bigl(2\sqrt{\mu_C}+\bar\Delta\bigr)}+\frac{2\eta}{c_2}\,\frac{\sw(\delta)}{\seps(\sigma_C)}\,\avg{C^2}^{1/2}\Bigr],
\label{eq:gerr}
\end{equation}
where $R_p=\sup_{0\le s\le1}\rho_p'(s)/\rho_p(s)$, $\Delta_j=\|u_j-\uh^{(j)}\|_a$ is the energy error $\|e\|_a$ of Lemma~\ref{lem:energy} for realization $j$, and $\bar\Delta=\avg{\Delta^2}^{1/2}$.
\end{corollary}

\begin{proof}
Let $e_j$, $\widehat e_j$ be the energy densities of $u_j$, $\uh^{(j)}$. By symmetry of $\mathbb C_0$, $$\widehat e_j-e_j=E\,\mathbb C_0\varepsilon(\uh^{(j)}-u_j):\varepsilon(\uh^{(j)}+u_j);$$ the Cauchy--Schwarz inequality gives {$$\|\rho_p(\widehat e_j-e_j)\|_{L^1}\le\Delta_j(2\sqrt{C_j}+\Delta_j),$$ and $\|\rho_pe_j\|_{L^1}=C_j$}. Write
\[
\widehat g_\eta-g_\eta=-\rho_p'(\phi)\Bigl[\sum_jw_j\widetilde\beta_j(\widehat e_j-e_j)+\sum_jw_j(\widetilde\beta_j-\beta_j)e_j\Bigr]
\]
and use {$0\le\rho_p'\le R_p\rho_p$}. {By the Cauchy--Schwarz inequality,} $$\sum_jw_j\Delta_j(2\sqrt{C_j}+\Delta_j)\le{\bar\Delta(2\sqrt{\mu_C}+\bar\Delta)}.$$ The second sum is bounded by {$R_p\avg{(\widetilde\beta-\beta)^2}^{1/2}\avg{C^2}^{1/2}$}, and \eqref{eq:beta} completes the proof.
\end{proof}

The first term in \eqref{eq:gerr} is controlled by the state training and the second is the fluctuation term of Proposition~\ref{prop:pert}. {For $p>1$ and $p\rho_{\min}\le1$, $$R_p=\bigl(\frac{1-\rho_{\min}}{\rho_{\min}}\bigr)^{1/p}(p-1)^{(p-1)/p}.$$ By \eqref{eq:ei}, $$\bar\Delta^2=2\avg{\Pi_j(\uh^{(j)})-\Pi_j(u_j)},$$ where $\Pi_j$ is the potential energy of realization $j$. For $w_j=1/N$, this quantity equals twice the excess of the exactly integrated state loss \eqref{eq:Lu} over the mean potential energy of the exact states, and is therefore unavailable during training. Together with the omitted collocation errors, this makes \eqref{eq:gerr} a qualitative statement;} it concerns the unscaled field before the multiplication by $\chi_n$ and the differentiation through the design network, and the directional accuracy of the resulting parameter gradients is examined numerically in Section~\ref{sec:frozen}.\par}

\section{Numerical experiments}
\label{sec:numerics}

The experiments address two questions: how the designs of the two methods perform under a common FE assessment and at what computing cost (Sections~\ref{sec:quality} and~\ref{sec:scaling}), and, for a fixed design, how accurately the DeepONet reproduces the FE states, compliance statistics and design gradients (Section~\ref{sec:frozen}). The latter tests the mechanisms of Section~\ref{sec:analysis}.

\begin{figure}[!htbp]
\centering
\begin{tikzpicture}[scale=1.75,>={Stealth[length=2mm]}]
\begin{scope}
 \draw[thick,fill=gray!8] (0,0) rectangle (2,1);
 \fill[pattern=north east lines] (-0.12,0) rectangle (0,1);
 \draw[very thick,red!70!black] (2,0.475)--(2,0.525);
 \draw[->,red!70!black,thick] (2.08,0.62)--(2.08,0.38);
 \node[font=\footnotesize] at (1,-0.45) {(a)};
\end{scope}
\begin{scope}[shift={(2.6,0)}]
 \draw[thick,fill=gray!8] (0,0) rectangle (2,1);
 \fill[pattern=north east lines] (-0.12,0) rectangle (0,1);
 \draw[very thick,red!70!black] (2,0)--(2,0.05);
 \draw[->,red!70!black,thick] (2.08,0.14)--(2.08,-0.10);
 \node[font=\footnotesize] at (1,-0.45) {(b)};
\end{scope}
\begin{scope}[shift={(5.3,0)}]
 \draw[thick,fill=gray!8] (0,0) rectangle (1.5,1);
 \fill[pattern=north east lines] (0,-0.1) rectangle (0.075,0);
 \fill[pattern=north east lines] (1.425,-0.1) rectangle (1.5,0);
 \draw[very thick,red!70!black] (0.725,0)--(0.775,0);
 \draw[->,red!70!black,thick] (0.75,0.0)--(0.75,-0.25);
 \draw[->,red!70!black] (0.75,-0.25)--(0.62,-0.25);
 \draw[->,red!70!black] (0.75,-0.25)--(0.88,-0.25);
 \node[font=\footnotesize] at (0.75,-0.45) {(c)};
\end{scope}
\begin{scope}[shift={(7.4,0)}]
 \draw[thick,fill=gray!8] (0,0) rectangle (1.5,1);
 \fill[pattern=north east lines] (0,-0.1) rectangle (0.075,0);
 \fill[pattern=north east lines] (1.425,-0.1) rectangle (1.5,0);
 \foreach \c in {0.375,0.75,1.125}{
  \draw[very thick,red!70!black] (\c-0.025,0)--(\c+0.025,0);
  \draw[->,red!70!black,thick] (\c,0)--(\c,-0.25);
  \draw[->,red!70!black] (\c,-0.25)--(\c-0.1,-0.25);
  \draw[->,red!70!black] (\c,-0.25)--(\c+0.1,-0.25);}
 \node[font=\footnotesize] at (0.75,-0.45) {(d)};
\end{scope}
\begin{scope}[shift={(1.0,-1.85)},x={(1cm,0cm)},y={(0cm,1cm)},z={(0.42cm,0.28cm)}]
 \fill[pattern=north east lines] (-0.12,0,0)--(0,0,0)--(0,1,0)--(-0.12,1,0)--cycle;
 \fill[pattern=north east lines] (-0.12,1,0)--(0,1,0)--(0,1,0.5)--(-0.12,1,0.5)--cycle;
 \draw[thick,fill=gray!8] (0,0,0)--(2,0,0)--(2,1,0)--(0,1,0)--cycle;
 \draw[thick,fill=gray!3] (0,1,0)--(2,1,0)--(2,1,0.5)--(0,1,0.5)--cycle;
 \draw[thick,fill=gray!15] (2,0,0)--(2,1,0)--(2,1,0.5)--(2,0,0.5)--cycle;
 \draw[densely dashed,gray] (0,0,0.5)--(2,0,0.5) (0,0,0.5)--(0,1,0.5) (0,0,0)--(0,0,0.5);
 \draw[very thick,red!70!black] (2,0.5,0)--(2,0.5,0.5);
 \draw[->,red!70!black,thick] (2.16,0.74,0.25)--(2.16,0.5,0.25);
 \node[font=\footnotesize] at (1.0,-0.85,0) {(e)};
\end{scope}
\begin{scope}[shift={(5.4,-1.85)},x={(1cm,0cm)},y={(0cm,1cm)},z={(0.42cm,-0.28cm)}]
 \draw[thick,fill=gray!8] (0,0,0)--(1.5,0,0)--(1.5,1,0)--(0,1,0)--cycle;
 \draw[thick,fill=gray!15] (1.5,0,0)--(1.5,1,0)--(1.5,1,1)--(1.5,0,1)--cycle;
 \draw[thick,fill=gray!3] (0,0,0)--(1.5,0,0)--(1.5,0,1)--(0,0,1)--cycle;
 \draw[densely dashed,gray] (0,1,1)--(1.5,1,1) (0,1,1)--(0,0,1) (0,1,1)--(0,1,0);
 \foreach \cx/\sx in {0/1,1.5/-1}{\foreach \cz/\sz in {0/1,1/-1}{
  \fill[pattern=north east lines] (\cx,0,\cz)--plot[domain=0:90,samples=12] ({\cx+\sx*0.15*cos(\x)},0,{\cz+\sz*0.15*sin(\x)})--cycle;}}
 \fill[red!70!black,opacity=0.8] (0.625,0,0.375)--(0.875,0,0.375)--(0.875,0,0.625)--(0.625,0,0.625)--cycle;
 \draw[->,red!70!black,thick] (0.75,0,0.5)--(0.75,-0.35,0.5);
 \draw[->,red!70!black] (0.75,-0.35,0.5)--(0.6,-0.35,0.5);
 \draw[->,red!70!black] (0.75,-0.35,0.5)--(0.9,-0.35,0.5);
 \draw[->,red!70!black] (0.75,-0.35,0.5)--(0.75,-0.35,0.25);
 \draw[->,red!70!black] (0.75,-0.35,0.5)--(0.75,-0.35,0.75);
 \node[font=\footnotesize] at (0.96,-0.85,0) {(f)};
\end{scope}
\end{tikzpicture}
\caption{Schematic illustration of the six benchmark problems: (a) cantilever, (b) corner-loaded cantilever, (c) single-load bridge, (d) three-load bridge, (e) 3D cantilever, and (f) 3D bridge. Hatched regions indicate clamped boundaries, red segments and patches indicate loaded boundary regions, and horizontal arrows indicate random horizontal load components. In (e), the load acts on a strip spanning the thickness; in (f), the four bottom corners are clamped and the load acts on a central patch of the bottom face.}
\label{fig:setup}
\end{figure}
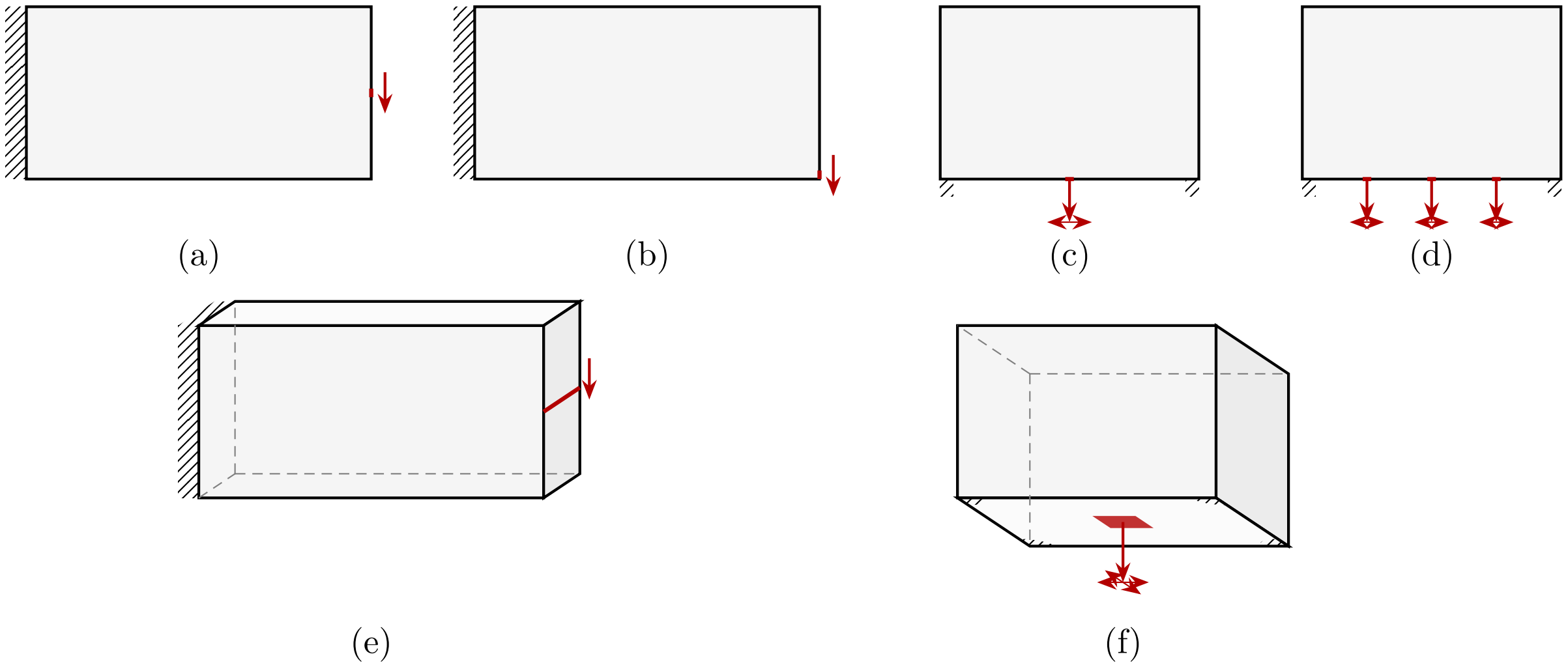

In the numerical experiments we consider the following six cases. See Fig.~\ref{fig:setup} for a schematic illustration of the benchmark geometries, loads and supports, and Table~\ref{tab:setup} for the discretizations. In all cases the tractions act on finite boundary segments or patches, the rest of the boundary is traction free, $\nu=0.4$ and $\rho_{\min}=10^{-3}$.
\begin{itemize}\sloppy\setlength{\itemsep}{1pt}
\item[(a)] The cantilever problem with the design domain $D=(-1,1)\times(-0.5,0.5)$ and $\Vf=0.5$. The left side is clamped, and a traction $(0,-1)^{\top}$ acts on $|y|\le0.025$ in the middle of the right side. The modulus is $E=1+2\delta\xi_E[\sin(3\pi x)\cos(3\pi y)+1]$ with $\delta=0.25$ and $\xi_E\sim\mathcal U(0,1)$; the load is deterministic, and the design is symmetric about $y=0$.
\item[(b)] The corner-loaded cantilever. The settings are identical with (a) except that the traction acts on $-0.5\le y\le-0.45$ at the lower end of the right side and no design symmetry is imposed.
\item[(c)] The single-load bridge with $D=(0,1.5)\times(0,1)$ and $\Vf=0.2$. The boundary within radius $0.075$ of the two lower corners is fixed, and a traction $(Y,-1)^{\top}$ with $Y\sim\mathcal U(-\frac12,\frac12)$ acts on $|x-0.75|\le0.025$ in the middle of the bottom side, so that $\xi_t=Y$. The modulus is the lognormal field \eqref{eq:kl} with ten random variables $\xi_E=(\xi_1,\dots,\xi_{10})$, so that $d_\xi=11$, and the design is symmetric about $x=0.75$.
\item[(d)] The multi-load bridge. The settings are identical with (c) except that three tractions $(Y_i,-1)^{\top}$, $Y_i\sim\mathcal U(-\frac12,\frac12)$ independent, act simultaneously on bottom segments of length $0.05$ centred at $x=0.375,0.75,1.125$; hence $\xi_t=(Y_1,Y_2,Y_3)$, $d_\xi=13$ and the compliance contains the load interactions.
\item[(e)] The three-dimensional cantilever with $D=(-1,1)\times(-0.5,0.5)\times(-0.25,0.25)$ and $\Vf=0.5$. The left face is clamped, a traction $(0,-1,0)^{\top}$ acts on the strip $|y|\le0.025$ of the right face through the thickness, $E=1+0.4\xi_E\{1-\sin(3\pi x)\cos(3\pi y)\cos(3\pi z)\}$ with $\xi_E\sim\mathcal U(0,1)$; the load is deterministic, and the design is symmetric about $y=0$ and $z=0$.
\item[(f)] The three-dimensional bridge with $D=(0,1.5)\times(0,1)\times(0,1)$ and $\Vf=0.15$. The boundary within radius $0.15$ of the four bottom corners is fixed, and a traction $(Y_x,-1,Y_z)^{\top}$, where $Y_x$ and $Y_z$ are independent and uniform on $(-\frac12,\frac12)$, acts on the $0.25\times0.25$ patch at the centre of the bottom face, so that $\xi_t=(Y_x,Y_z)$. The modulus is the three-dimensional version of \eqref{eq:kl} with $\xi_E=(\xi_1,\dots,\xi_{10})$, so that $d_\xi=12$, and the design is symmetric about $x=0.75$ and $z=0.5$.
\end{itemize}
In cases (c), (d) and (f) the modulus is $E=1+0.2\exp\{F_1+F_2F_0\}$, where $F_0$ is a centred Gaussian random field with covariance $\mathrm{Cov}(x,x')=0.25^2\exp(-\|x-x'\|/0.25)$. Its Karhunen--Lo\`eve (KL) expansion reads
\begin{equation}
F_0(x,\omega)=\sum_{k=1}^{\infty}\sqrt{\lambda_k}\,{\psi_k}(x)\,\xi_k(\omega),
\label{eq:kl}
\end{equation}
where $\xi_k\sim\mathcal N(0,1)$ are i.i.d.\ and $(\lambda_k,\psi_k)$ are the eigenpairs of the covariance operator on $D$ with $\lambda_1\ge\lambda_2\ge\dots$. We retain the first ten terms, as in~\cite{li2025multimode}, where the same field is used; the truncated field defines the random input of the problem, and both methods solve the same truncated problem. The deterministic functions are $F_1=-0.845\log(1+\Psi_d)$ and $F_2=1.3\sqrt{\log(1+\Psi_d)}$ with $\Psi_d=16^d\prod_i\hat x_i^2(1-\hat x_i)^2$ in normalized coordinates $\hat x$. Risk-neutral and robust designs are computed for $\eta\in\{0,1,2,3\}$ in cases (c) and (d) and for $\eta\in\{0,3\}$ otherwise, and each case has one deterministic design per method.

\begin{table}[!htbp]
\centering\footnotesize
\setlength{\tabcolsep}{4pt}
\caption{Discretization data. Meshes are cells per direction, split into P1 triangles/tetrahedra. $N$: sample size per iteration; $M$: number of samples of the independent assessment.}
\label{tab:setup}
\begin{tabular}{@{}lrrcllr@{}}
\toprule
Case & $d_\xi$ & $\Vf$ & $N$ & FEM-RTO mesh & Assessment mesh & $M$\\
\midrule
(a) & 1 & 0.50 & 32 & $240\times120$ & $240\times120$ & 256\\
(b) & 1 & 0.50 & 32 & $240\times120$ & $240\times120$ & 256\\
(c) & 11 & 0.20 & 32, 80, 128 & $180\times120$ & $180\times120$ & 256\\
(d) & 13 & 0.20 & 128 & $180\times120$ & $180\times120$ & 512\\
(e) & 1 & 0.50 & 32 & $48\times40\times12$ & $64\times40\times16$ & 256\\
(f) & 12 & 0.15 & 32, 64, 128 & $36\times24\times24$ & $48\times32\times32$ & 512\\
\bottomrule
\end{tabular}
\end{table}

\begin{table}[!htbp]
\centering\footnotesize
\caption{Network sizes of DeepONet-RTO ($K$, $K_u$: numbers of Fourier features of the design and state networks; $P$: separation rank; $N_c$: collocation points per iteration).}
\label{tab:nets}
\begin{tabular}{@{}lrrrrl@{}}
\toprule
Case & $K$ & $K_u$ & $P$ & $N_c$ & Branch hidden layers\\
\midrule
(a)--(d) & 576 & 2304 & 24 & 20000 & [64, 64]\\
(e) & 384 & 768 & 32 & 16000 & [32]\\
(f) & 1024 & 2304 & 24 & 15000 & [96, 96]\\
\bottomrule
\end{tabular}
\end{table}

Unless indicated otherwise, all runs use $N_{\rm out}=500$ outer iterations, with one design update per iteration initially and ten updates thereafter. The design learning rate is \(5\times10^{-4}\). Continuation is applied to the robust parameter \(\eta\), the SIMP exponent \(p\), the projection sharpness \(k\), and the volume penalty \(\lambda_v\). The Ginzburg–Landau parameters are \(\beta_{\rm GL}=\gamma=0.01\). The state network uses a learning rate of \(10^{-3}\) during pre-training and \(10^{-5}\) during optimization, with \(n_{\min}=20\), \(n_{\max}=40\), and \(r_{\rm tol}=10^{-3}\). Network sizes are reported in Table~\ref{tab:nets}. Minor adjustments are made for specific benchmarks: in case (b), \(\gamma=0.0125\) and both final designs are post-projected with \(k=7.5\); in case (e), DeepONet uses 50--100 inner steps with a learning rate of \(3\times10^{-5}\); in case (d), DeepONet-RTO uses a reduced design learning rate after iteration 300 for \(\eta\geq1\).

Each method produces its own final designs, which are evaluated by the common independent FE analysis described in Section~\ref{sec:method}; it yields $\mu_C$, $\sigma_C$ and $J_\eta$ for every design, and no neural prediction enters these numbers. The computing time is the recorded duration of the complete optimization on an {NVIDIA A100-PCIE-40GB} GPU, excluding the final assessment. The accuracy of the DeepONet state itself is examined separately in Section~\ref{sec:frozen}. Relative differences are $100(\text{DeepONet-RTO}/\text{FEM-RTO}-1)$; for $J_\eta$, positive values favour FEM-RTO.

\subsection{Design quality and computational cost}
\label{sec:quality}

\begin{figure}[!htbp]
\centering
{\footnotesize Case (a)}\\[0.5mm]
\begin{subfigure}[b]{.31\linewidth}\centering\includegraphics[width=\linewidth]{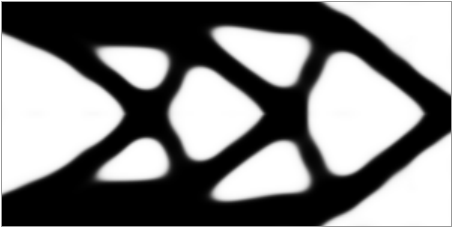}\caption{DeepONet-RTO, deterministic}\end{subfigure}\hfill
\begin{subfigure}[b]{.31\linewidth}\centering\includegraphics[width=\linewidth]{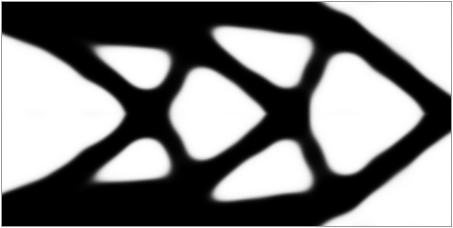}\caption{DeepONet-RTO, $\eta=0$}\end{subfigure}\hfill
\begin{subfigure}[b]{.31\linewidth}\centering\includegraphics[width=\linewidth]{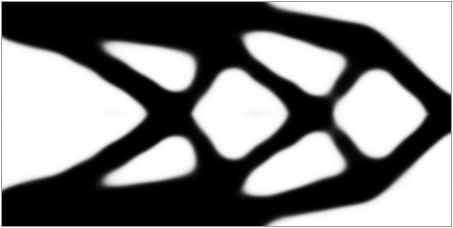}\caption{DeepONet-RTO, $\eta=3$}\end{subfigure}\\[1mm]
\begin{subfigure}[b]{.31\linewidth}\centering\includegraphics[width=\linewidth]{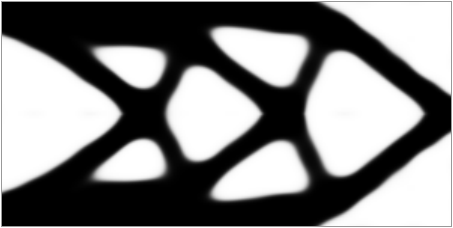}\caption{FEM-RTO, deterministic}\end{subfigure}\hfill
\begin{subfigure}[b]{.31\linewidth}\centering\includegraphics[width=\linewidth]{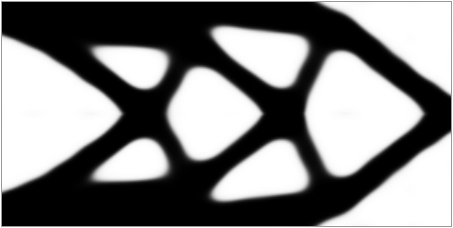}\caption{FEM-RTO, $\eta=0$}\end{subfigure}\hfill
\begin{subfigure}[b]{.31\linewidth}\centering\includegraphics[width=\linewidth]{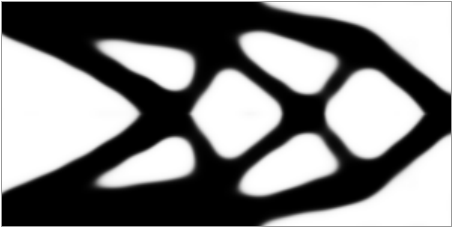}\caption{FEM-RTO, $\eta=3$}\end{subfigure}\\[1mm]
{\footnotesize Case (b)}\\[0.5mm]
\begin{subfigure}[b]{.31\linewidth}\centering\includegraphics[width=\linewidth]{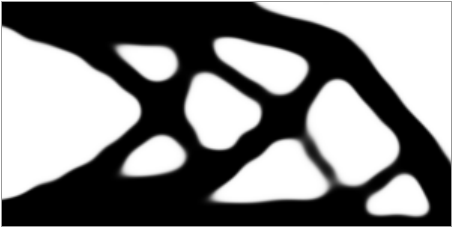}\caption{DeepONet-RTO, deterministic}\end{subfigure}\hfill
\begin{subfigure}[b]{.31\linewidth}\centering\includegraphics[width=\linewidth]{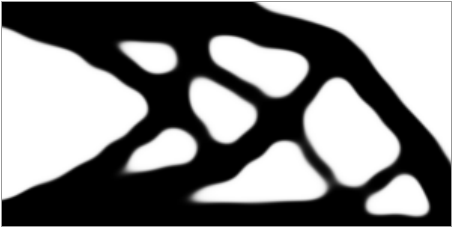}\caption{DeepONet-RTO, $\eta=0$}\end{subfigure}\hfill
\begin{subfigure}[b]{.31\linewidth}\centering\includegraphics[width=\linewidth]{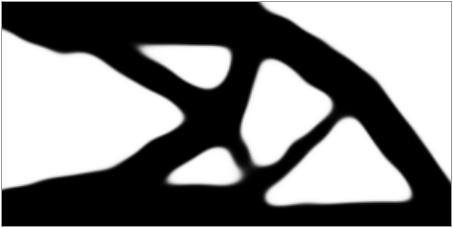}\caption{DeepONet-RTO, $\eta=3$}\end{subfigure}\\[1mm]
\begin{subfigure}[b]{.31\linewidth}\centering\includegraphics[width=\linewidth]{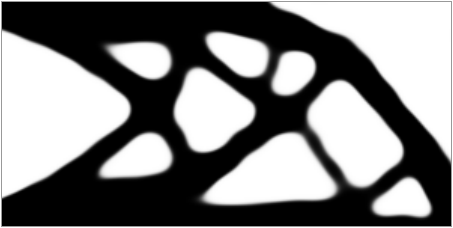}\caption{FEM-RTO, deterministic}\end{subfigure}\hfill
\begin{subfigure}[b]{.31\linewidth}\centering\includegraphics[width=\linewidth]{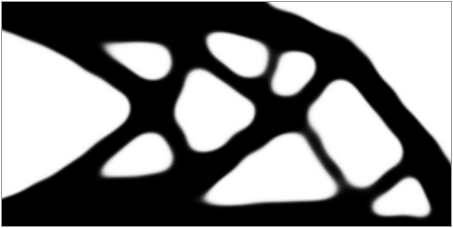}\caption{FEM-RTO, $\eta=0$}\end{subfigure}\hfill
\begin{subfigure}[b]{.31\linewidth}\centering\includegraphics[width=\linewidth]{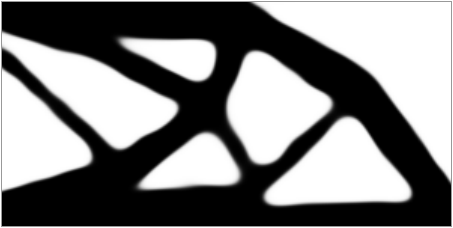}\caption{FEM-RTO, $\eta=3$}\end{subfigure}\\[1mm]
\caption{Two-dimensional cantilevers, cases (a) and (b), $N=32$: deterministic, risk-neutral ($\eta=0$) and robust ($\eta=3$) designs obtained by DeepONet-RTO and FEM-RTO. Continuous phase fields are shown (black: $\phi=1$). {The risk-neutral and robust designs are assessed in Table~\ref{tab:quality}.}}
\label{fig:topo2d}
\end{figure}

\begin{figure}[!htbp]
\centering
{\footnotesize Case (c)}\\[0.5mm]
\begin{subfigure}[b]{.29\linewidth}\centering\includegraphics[width=\linewidth]{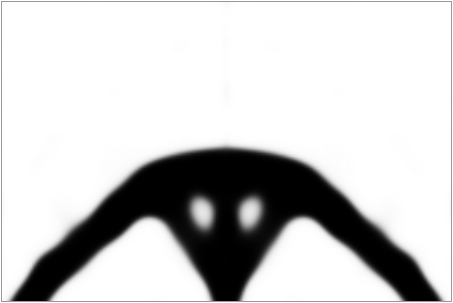}\caption{DeepONet-RTO, deterministic}\end{subfigure}\hfill
\begin{subfigure}[b]{.29\linewidth}\centering\includegraphics[width=\linewidth]{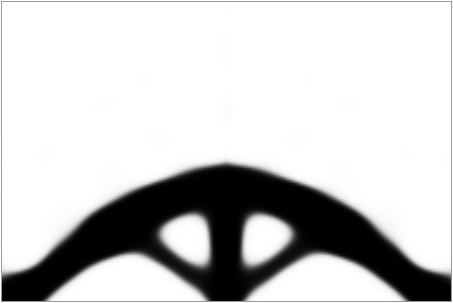}\caption{DeepONet-RTO, $\eta=0$}\end{subfigure}\hfill
\begin{subfigure}[b]{.29\linewidth}\centering\includegraphics[width=\linewidth]{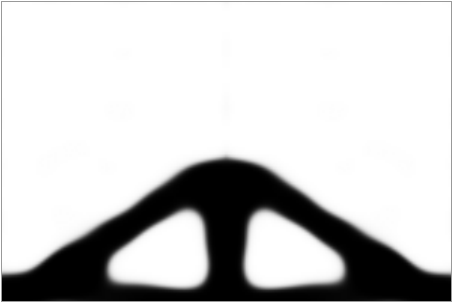}\caption{DeepONet-RTO, $\eta=3$}\end{subfigure}\\[1mm]
\begin{subfigure}[b]{.29\linewidth}\centering\includegraphics[width=\linewidth]{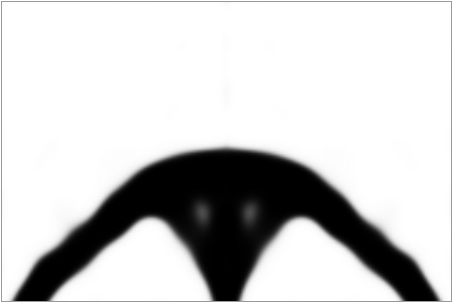}\caption{FEM-RTO, deterministic}\end{subfigure}\hfill
\begin{subfigure}[b]{.29\linewidth}\centering\includegraphics[width=\linewidth]{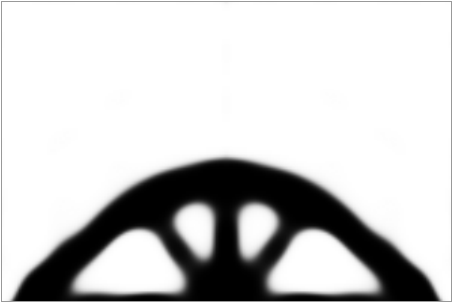}\caption{FEM-RTO, $\eta=0$}\end{subfigure}\hfill
\begin{subfigure}[b]{.29\linewidth}\centering\includegraphics[width=\linewidth]{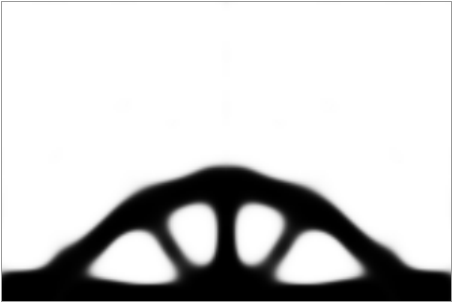}\caption{FEM-RTO, $\eta=3$}\end{subfigure}\\[1mm]
{\footnotesize Case (d)}\\[0.5mm]
\begin{subfigure}[b]{.29\linewidth}\centering\includegraphics[width=\linewidth]{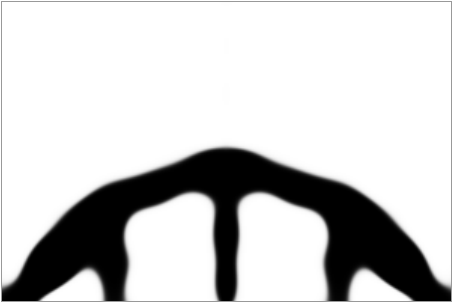}\caption{DeepONet-RTO, deterministic}\end{subfigure}\hfill
\begin{subfigure}[b]{.29\linewidth}\centering\includegraphics[width=\linewidth]{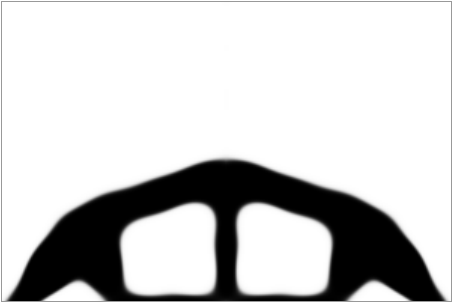}\caption{DeepONet-RTO, $\eta=0$}\end{subfigure}\hfill
\begin{subfigure}[b]{.29\linewidth}\centering\includegraphics[width=\linewidth]{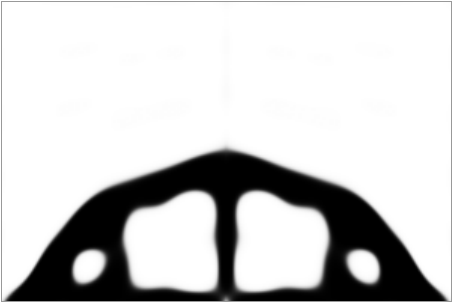}\caption{DeepONet-RTO, $\eta=3$}\end{subfigure}\\[1mm]
\begin{subfigure}[b]{.29\linewidth}\centering\includegraphics[width=\linewidth]{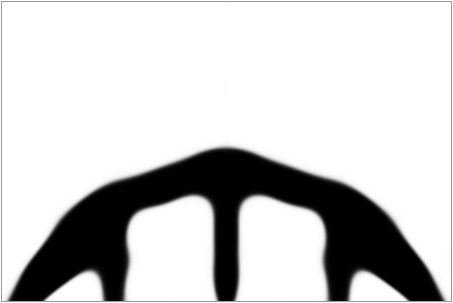}\caption{FEM-RTO, deterministic}\end{subfigure}\hfill
\begin{subfigure}[b]{.29\linewidth}\centering\includegraphics[width=\linewidth]{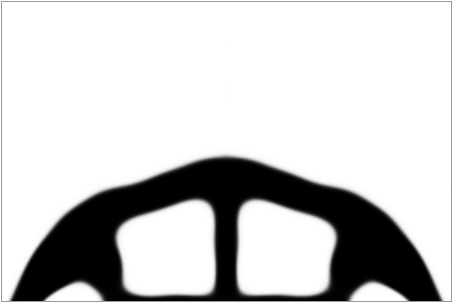}\caption{FEM-RTO, $\eta=0$}\end{subfigure}\hfill
\begin{subfigure}[b]{.29\linewidth}\centering\includegraphics[width=\linewidth]{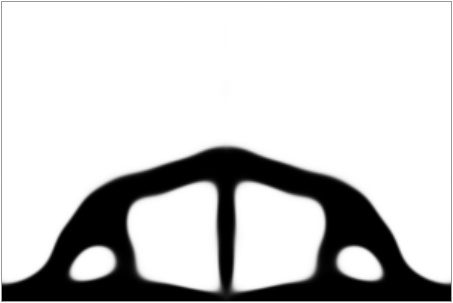}\caption{FEM-RTO, $\eta=3$}\end{subfigure}\\[1mm]
\caption{Two-dimensional bridges, cases (c) and (d), $N=128$: deterministic, risk-neutral ($\eta=0$) and robust ($\eta=3$) designs obtained by DeepONet-RTO and FEM-RTO. Continuous phase fields are shown (black: $\phi=1$). The designs for $\eta=1,2$ are evaluated in Table~\ref{tab:quality}.}
\label{fig:topo2dbridge}
\end{figure}

\begin{figure}[!htbp]
\centering
{\footnotesize Oblique view}\\[0.5mm]
\begin{subfigure}[b]{.29\linewidth}\centering\includegraphics[width=\linewidth]{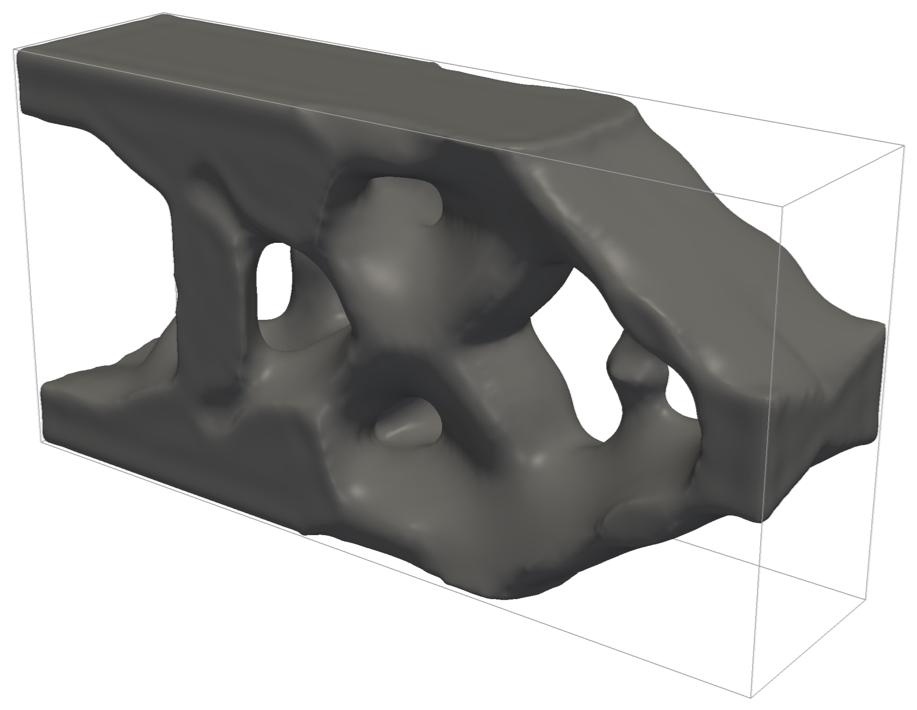}\caption{DeepONet-RTO, deterministic}\end{subfigure}\hfill
\begin{subfigure}[b]{.29\linewidth}\centering\includegraphics[width=\linewidth]{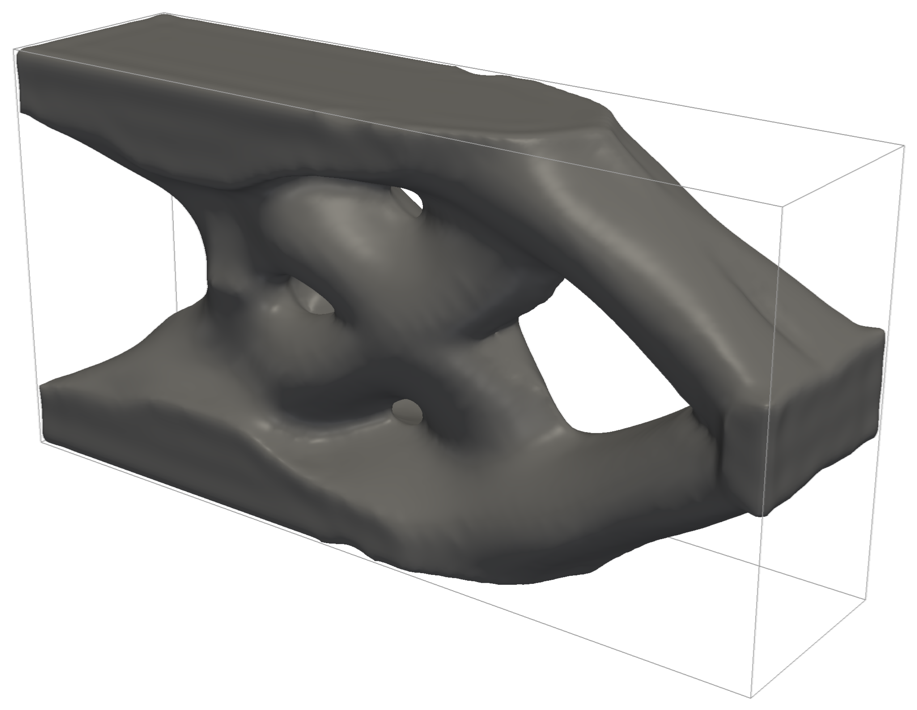}\caption{DeepONet-RTO, $\eta=0$}\end{subfigure}\hfill
\begin{subfigure}[b]{.29\linewidth}\centering\includegraphics[width=\linewidth]{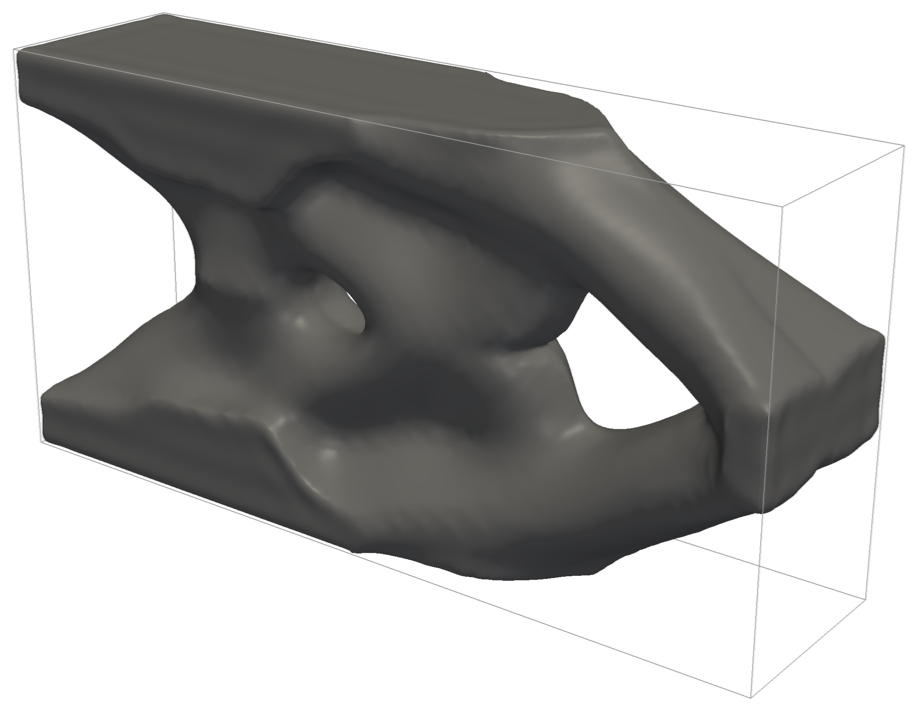}\caption{DeepONet-RTO, $\eta=3$}\end{subfigure}\\[1mm]
\begin{subfigure}[b]{.29\linewidth}\centering\includegraphics[width=\linewidth]{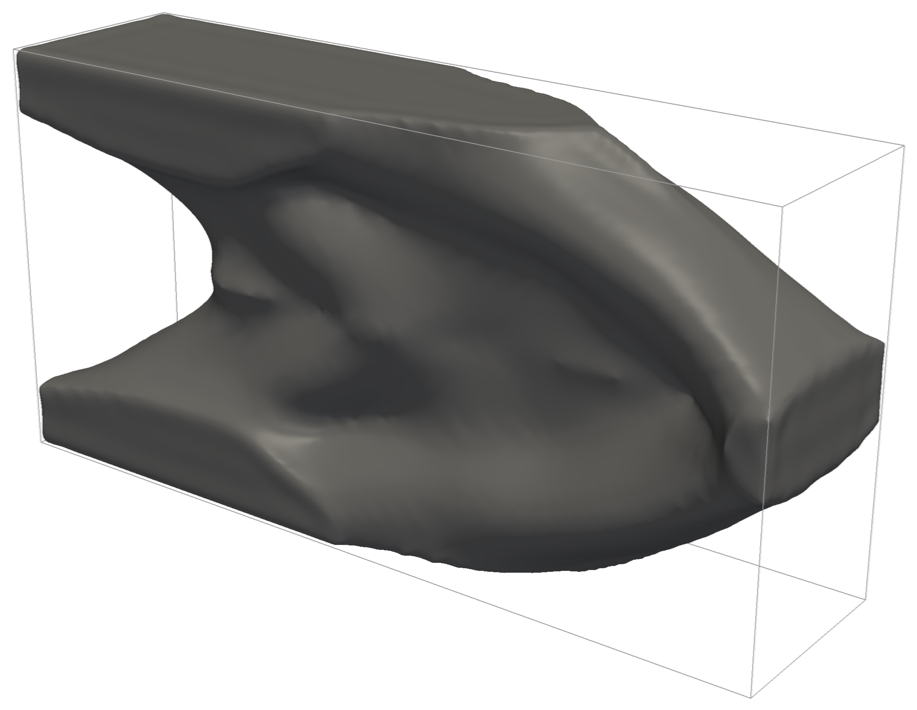}\caption{FEM-RTO, deterministic}\end{subfigure}\hfill
\begin{subfigure}[b]{.29\linewidth}\centering\includegraphics[width=\linewidth]{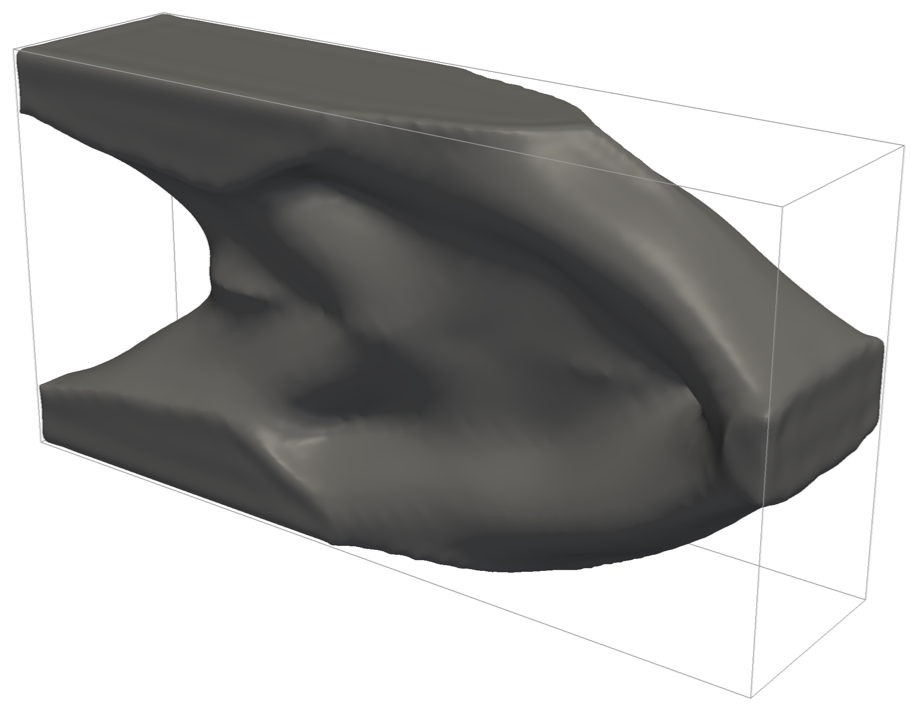}\caption{FEM-RTO, $\eta=0$}\end{subfigure}\hfill
\begin{subfigure}[b]{.29\linewidth}\centering\includegraphics[width=\linewidth]{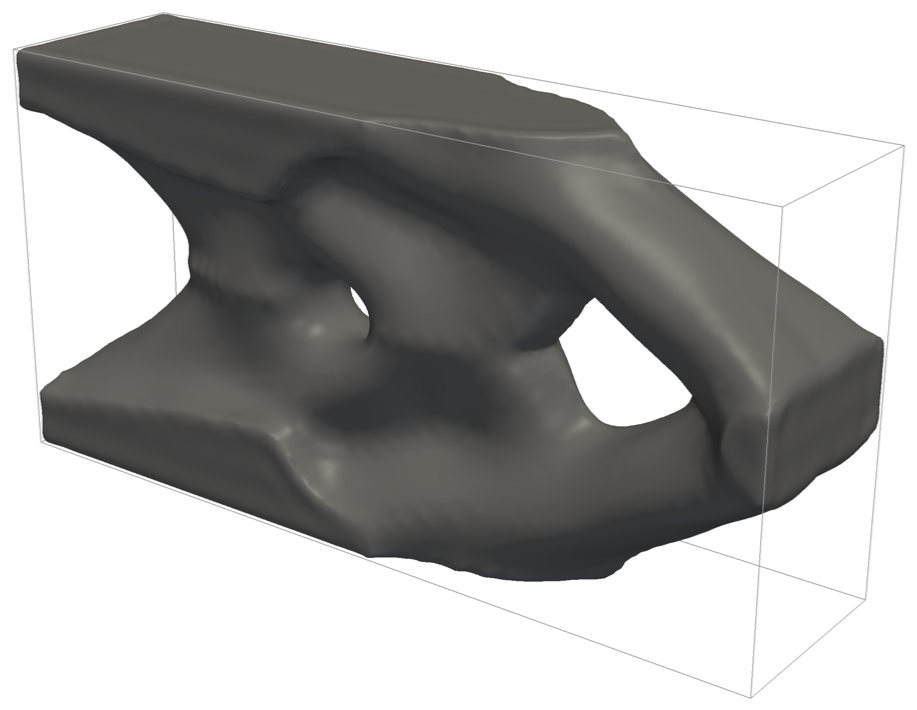}\caption{FEM-RTO, $\eta=3$}\end{subfigure}\\[1mm]
{\footnotesize Front view}\\[0.5mm]
\begin{subfigure}[b]{.29\linewidth}\centering\includegraphics[width=\linewidth]{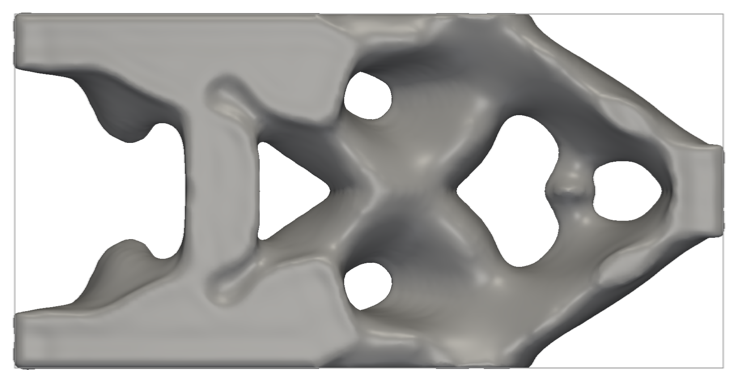}\caption{DeepONet-RTO, deterministic}\end{subfigure}\hfill
\begin{subfigure}[b]{.29\linewidth}\centering\includegraphics[width=\linewidth]{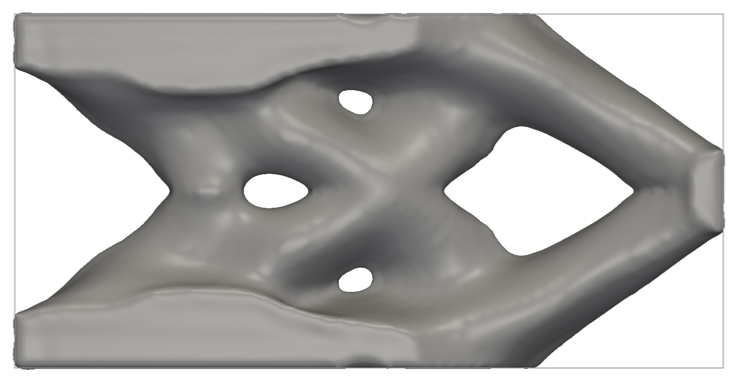}\caption{DeepONet-RTO, $\eta=0$}\end{subfigure}\hfill
\begin{subfigure}[b]{.29\linewidth}\centering\includegraphics[width=\linewidth]{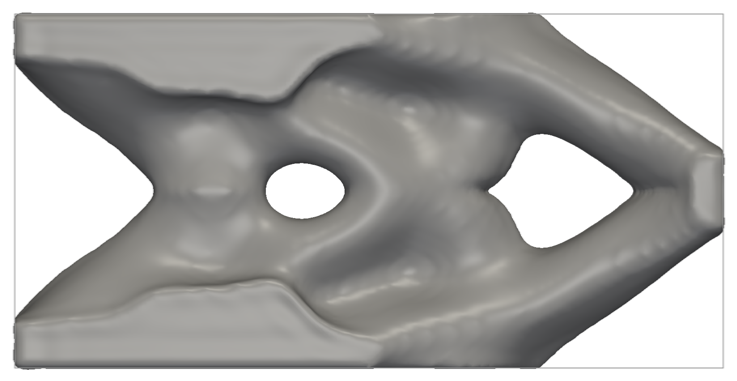}\caption{DeepONet-RTO, $\eta=3$}\end{subfigure}\\[1mm]
\begin{subfigure}[b]{.29\linewidth}\centering\includegraphics[width=\linewidth]{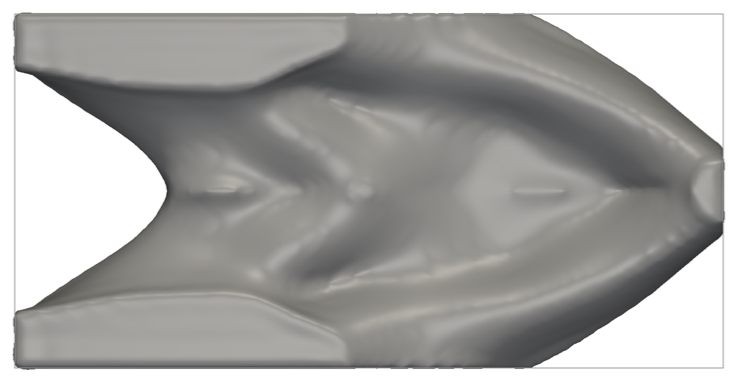}\caption{FEM-RTO, deterministic}\end{subfigure}\hfill
\begin{subfigure}[b]{.29\linewidth}\centering\includegraphics[width=\linewidth]{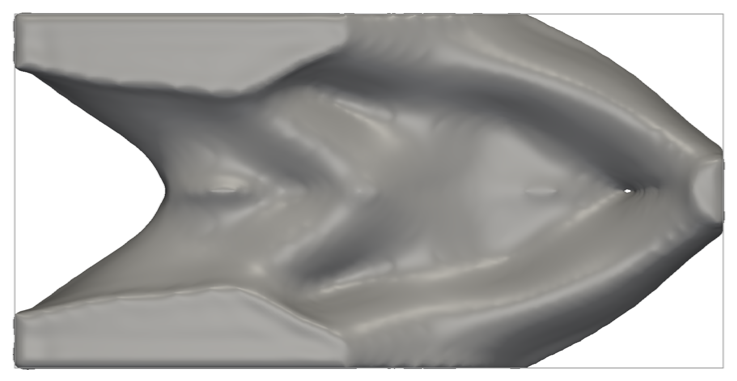}\caption{FEM-RTO, $\eta=0$}\end{subfigure}\hfill
\begin{subfigure}[b]{.29\linewidth}\centering\includegraphics[width=\linewidth]{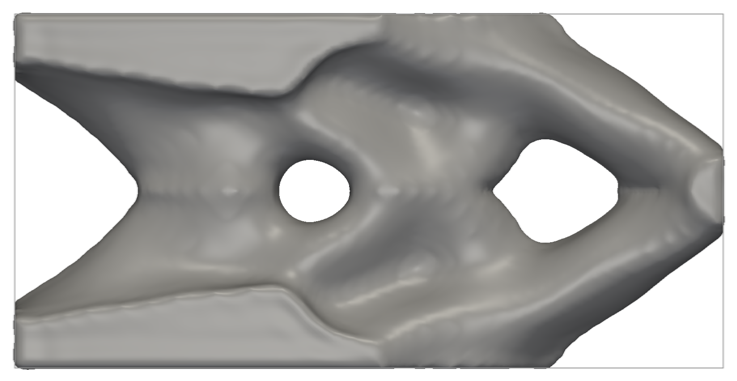}\caption{FEM-RTO, $\eta=3$}\end{subfigure}\\[1mm]
\caption{Three-dimensional cantilever, case (e), $N=32$: deterministic, risk-neutral ($\eta=0$) and robust ($\eta=3$) designs obtained by DeepONet-RTO and FEM-RTO, shown as the iso-volume $\phi\ge 0.5$ of the final phase field. The upper two rows show an oblique view and the lower two rows a front view along the thickness direction.}
\label{fig:topo3d}
\end{figure}

\begin{figure}[!htbp]
\centering
{\footnotesize Oblique view}\\[0.5mm]
\begin{subfigure}[b]{.30\linewidth}\centering\includegraphics[width=\linewidth]{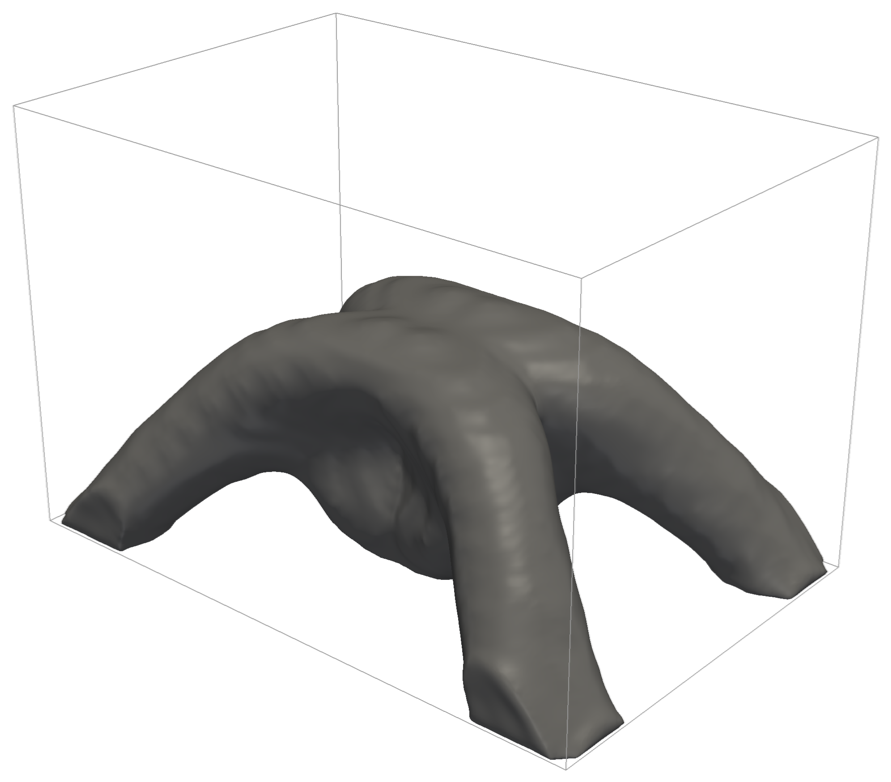}\caption{DeepONet-RTO, deterministic}\end{subfigure}\hfill
\begin{subfigure}[b]{.30\linewidth}\centering\includegraphics[width=\linewidth]{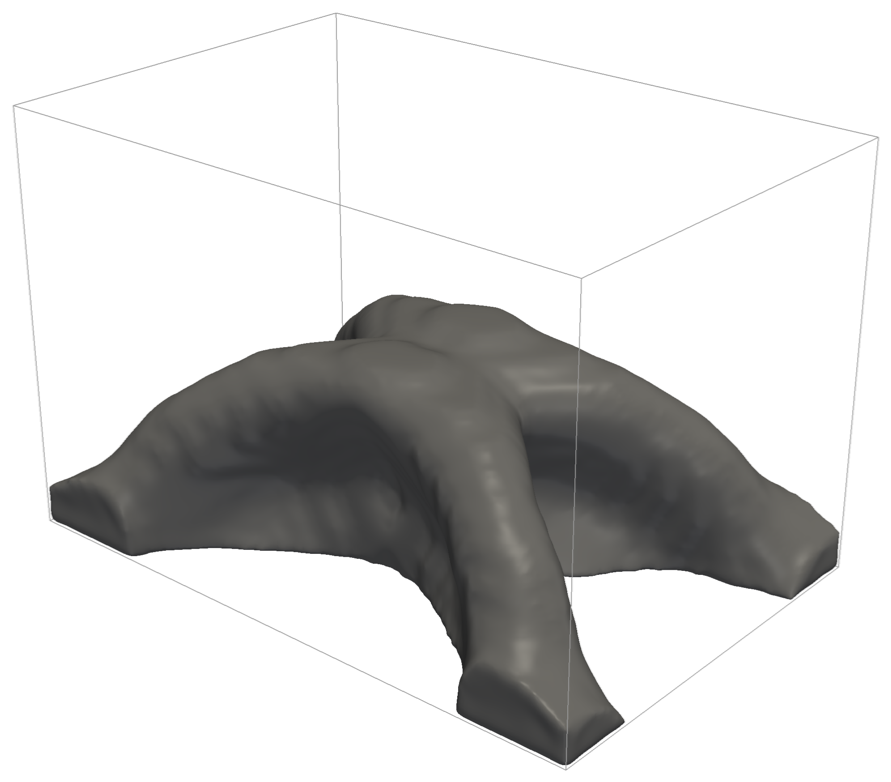}\caption{DeepONet-RTO, $\eta=0$}\end{subfigure}\hfill
\begin{subfigure}[b]{.30\linewidth}\centering\includegraphics[width=\linewidth]{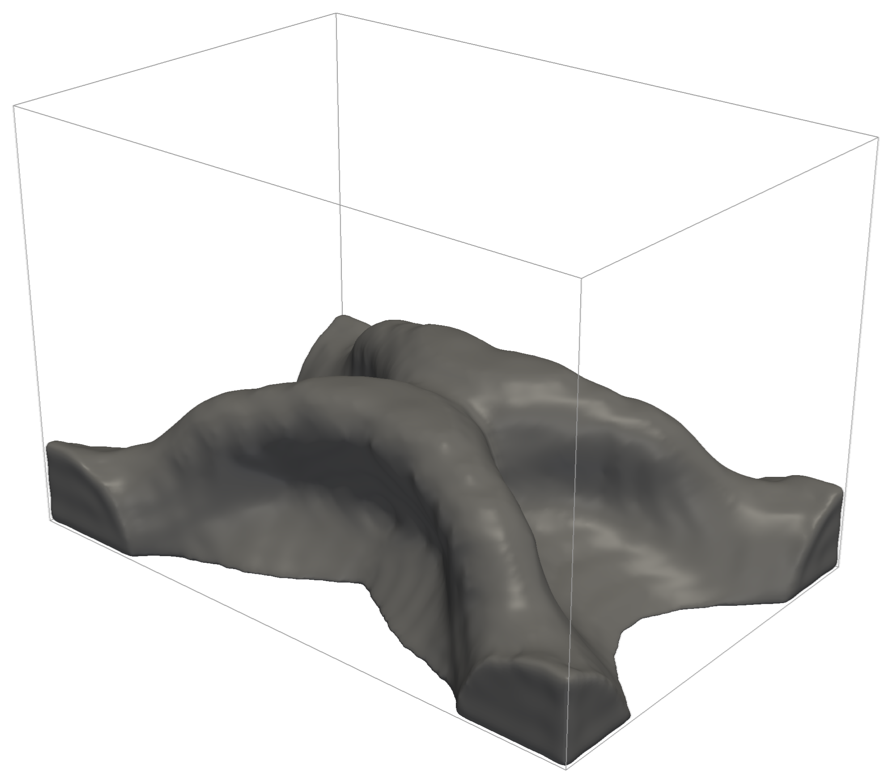}\caption{DeepONet-RTO, $\eta=3$}\end{subfigure}\\[1mm]
\begin{subfigure}[b]{.30\linewidth}\centering\includegraphics[width=\linewidth]{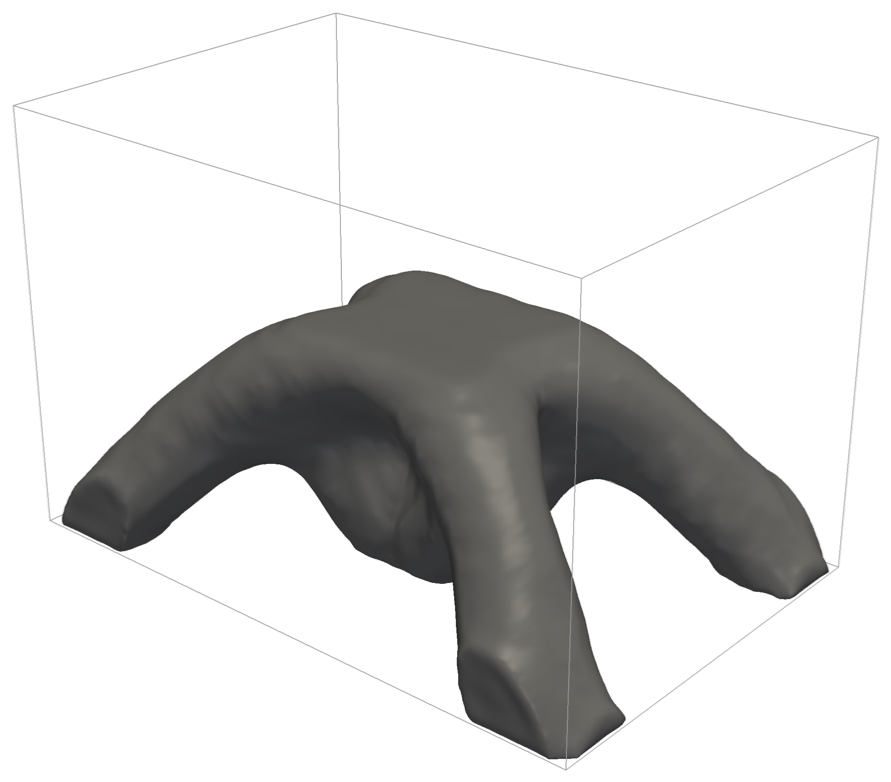}\caption{FEM-RTO, deterministic}\end{subfigure}\hfill
\begin{subfigure}[b]{.30\linewidth}\centering\includegraphics[width=\linewidth]{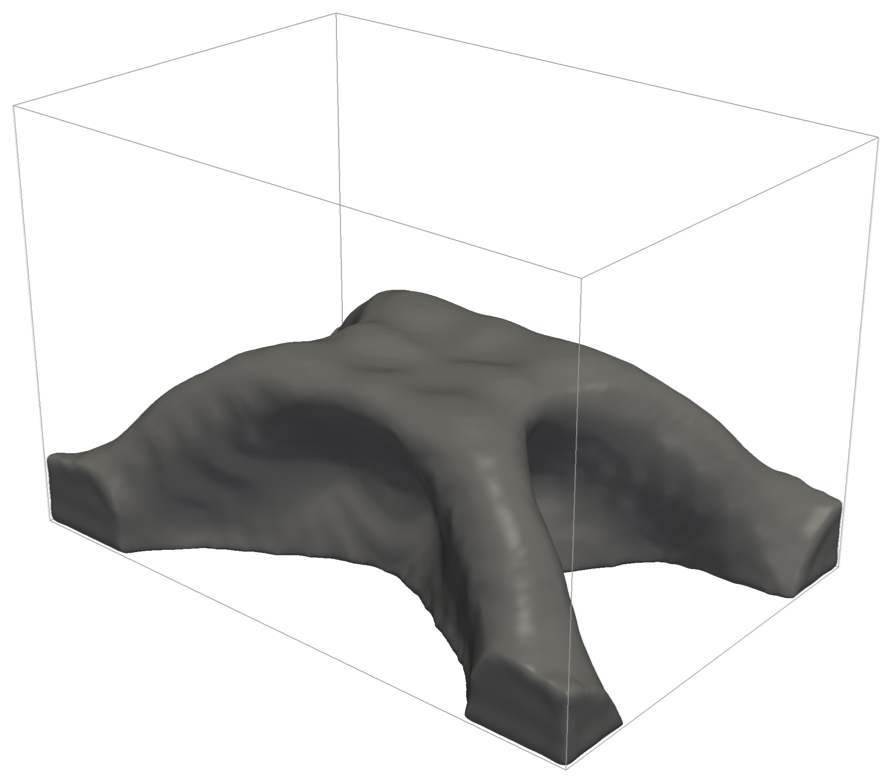}\caption{FEM-RTO, $\eta=0$}\end{subfigure}\hfill
\begin{subfigure}[b]{.30\linewidth}\centering\includegraphics[width=\linewidth]{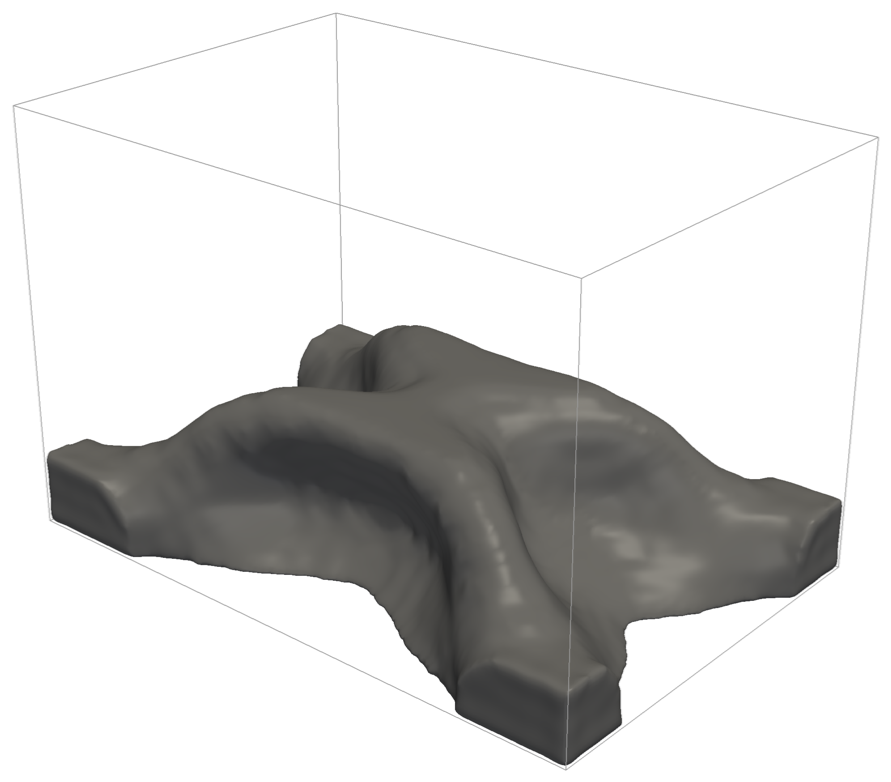}\caption{FEM-RTO, $\eta=3$}\end{subfigure}\\[1mm]
{\footnotesize Top view}\\[0.5mm]
\begin{subfigure}[b]{.30\linewidth}\centering\includegraphics[width=\linewidth]{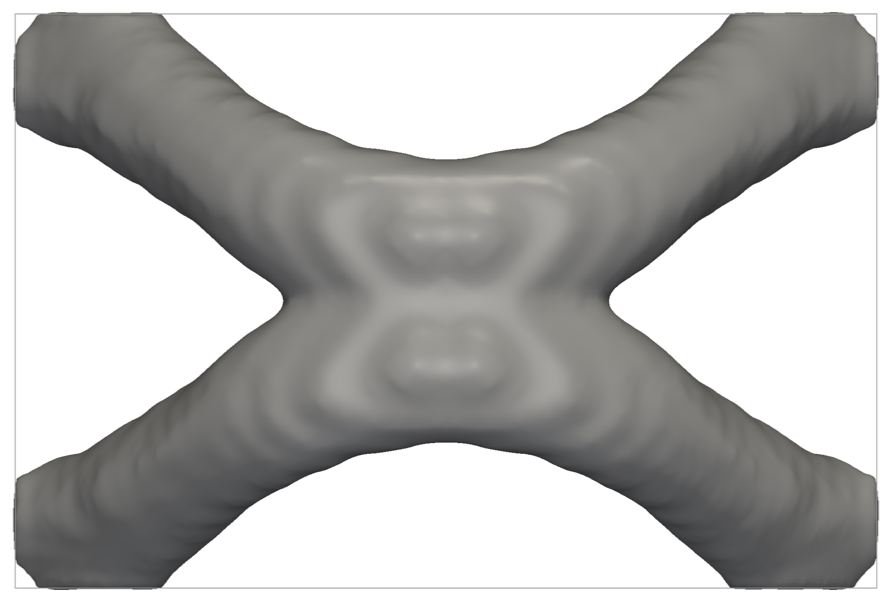}\caption{DeepONet-RTO, deterministic}\end{subfigure}\hfill
\begin{subfigure}[b]{.30\linewidth}\centering\includegraphics[width=\linewidth]{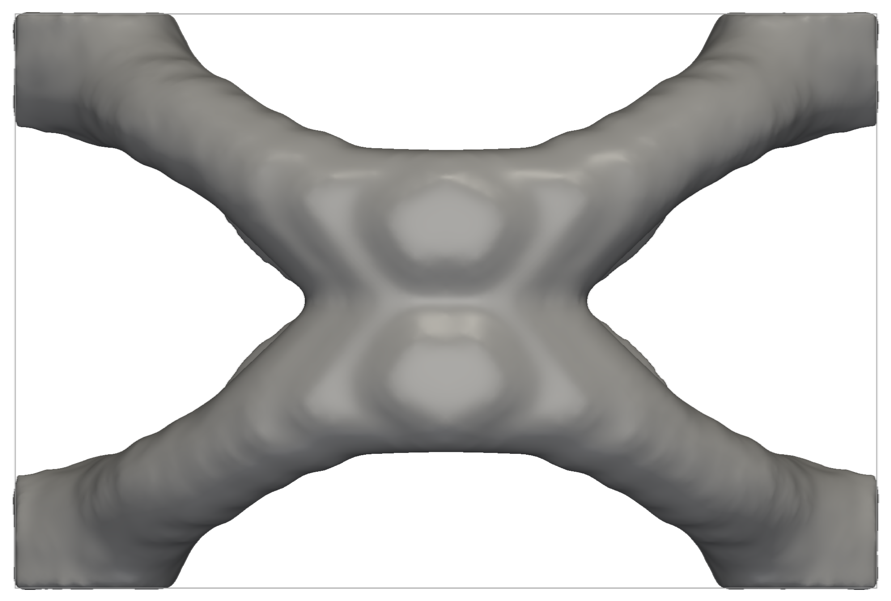}\caption{DeepONet-RTO, $\eta=0$}\end{subfigure}\hfill
\begin{subfigure}[b]{.30\linewidth}\centering\includegraphics[width=\linewidth]{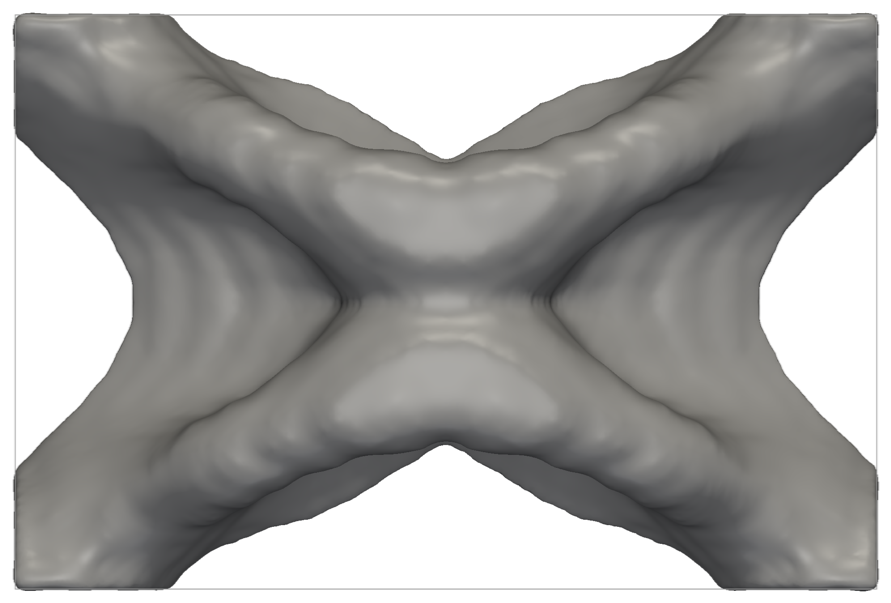}\caption{DeepONet-RTO, $\eta=3$}\end{subfigure}\\[1mm]
\begin{subfigure}[b]{.30\linewidth}\centering\includegraphics[width=\linewidth]{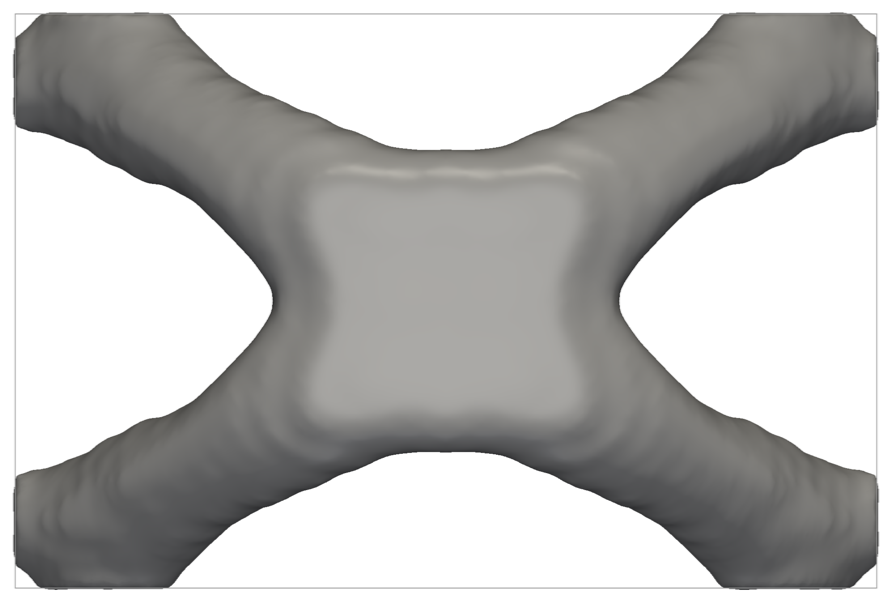}\caption{FEM-RTO, deterministic}\end{subfigure}\hfill
\begin{subfigure}[b]{.30\linewidth}\centering\includegraphics[width=\linewidth]{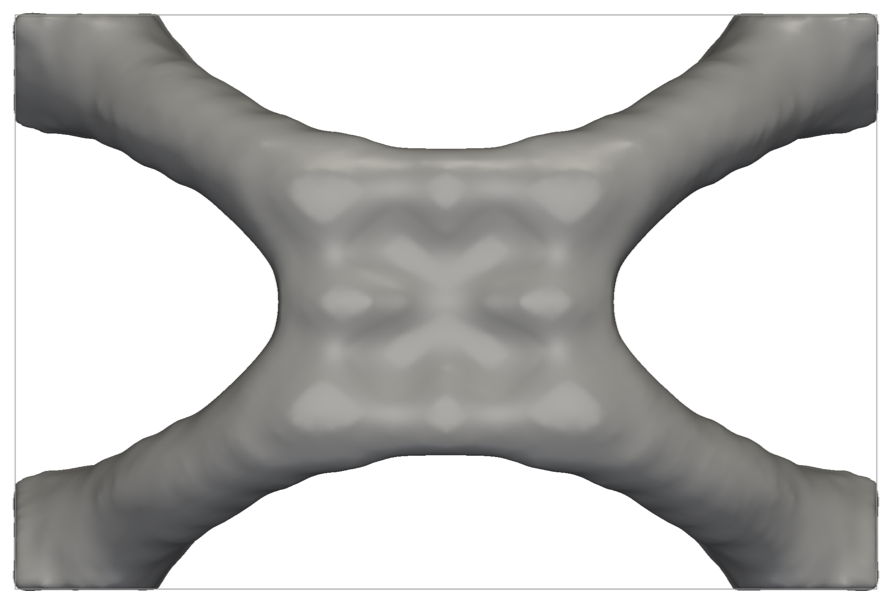}\caption{FEM-RTO, $\eta=0$}\end{subfigure}\hfill
\begin{subfigure}[b]{.30\linewidth}\centering\includegraphics[width=\linewidth]{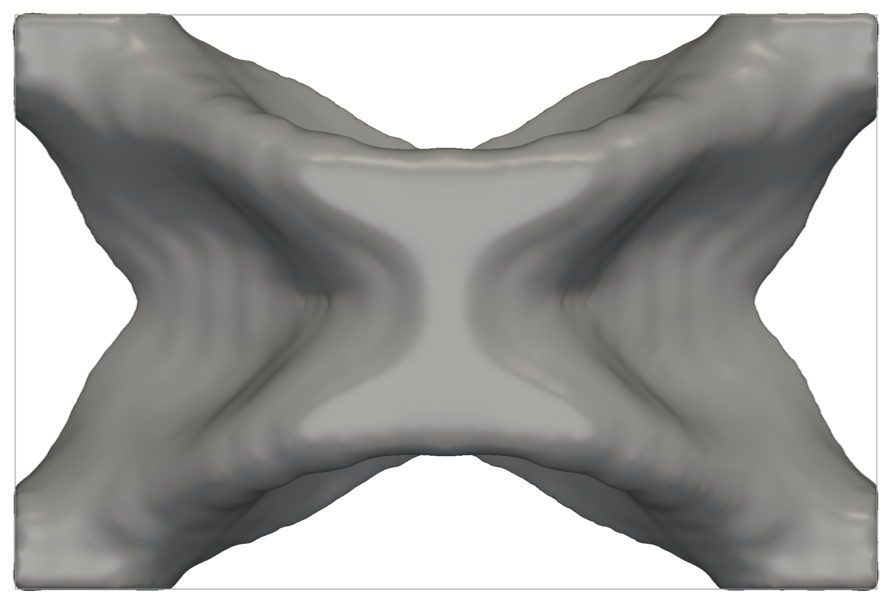}\caption{FEM-RTO, $\eta=3$}\end{subfigure}\\[1mm]
\caption{Three-dimensional bridge, case (f), $N=128$: deterministic, risk-neutral ($\eta=0$) and robust ($\eta=3$) designs obtained by DeepONet-RTO and FEM-RTO, shown as the iso-volume $\phi\ge 0.5$ of the final phase field. The upper two rows show an oblique view and the lower two rows a top view.}
\label{fig:topo3df}
\end{figure}

Figures~\ref{fig:topo2d}--\ref{fig:topo3df} show the designs and Table~\ref{tab:quality} their independent assessment. In most cases both methods yield similar overall layouts, while details such as the number and arrangement of members differ, most visibly in the robust designs of case (c). In almost all cases increasing $\eta$ from 0 to the largest tested value has the same qualitative effect: material is redistributed to reduce the compliance spread at the price of a higher mean. In case (c), for instance, $\eta=3$ reduces $\sigma_C$ by $69.1\%$ (DeepONet-RTO) and $57.4\%$ (FEM-RTO) at an increase of the mean by $11.9\%$ and $16.2\%$. The low-dimensional cantilevers show the same trade-off with smaller magnitudes (case (a): $\sigma_C$ $-7.5\%$/$-7.0\%$, mean $+2.4\%$/$+1.1\%$). 

\begin{table}[!htbp]
\centering\footnotesize
\setlength{\tabcolsep}{5pt}
\caption{Independent FE assessment of the final risk-neutral and robust designs.}
\label{tab:quality}
\begin{tabular}{@{}lccccccc@{}}
\toprule
& & \multicolumn{2}{c}{$\mu_C\ (\times10^{-2})$} & \multicolumn{2}{c}{$\sigma_C\ (\times10^{-3})$} & \multicolumn{2}{c}{$J_\eta$}\\
\cmidrule(lr){3-4}\cmidrule(lr){5-6}\cmidrule(l){7-8}
Case & $\eta$ & DeepONet-RTO & FEM-RTO & DeepONet-RTO & FEM-RTO & DeepONet-RTO & FEM-RTO\\
\midrule
(a) & 0 & 11.04 & 10.98 & 14.12 & 14.11 & 0.410 & 0.408\\
    & 3 & 11.30 & 11.09 & 13.07 & 13.12 & 1.646 & 1.643\\
(b) & 0 & 12.11 & 11.90 & 14.60 & 14.66 & 0.406 & 0.399\\
    & 3 & 12.68 & 12.17 & 13.25 & 12.73 & 1.571 & 1.508\\
(c) & 0 & 2.92 & 2.89 & 3.49 & 2.14 & 0.874 & 0.867\\
    & 1 & 3.15 & 3.07 & 1.26 & 1.26 & 1.214 & 1.190\\
    & 2 & 3.24 & 3.28 & 1.12 & 0.95 & 1.452 & 1.392\\
    & 3 & 3.26 & 3.36 & 1.08 & 0.91 & 1.672 & 1.596\\
(d) & 0 & 12.42 & 12.39 & 7.89 & 8.11 & 0.836 & 0.834\\
    & 1 & 13.62 & 14.54 & 3.63 & 2.62 & 1.745 & 1.577\\
    & 2 & 13.71 & 15.63 & 3.37 & 2.35 & 2.463 & 2.124\\
    & 3 & 14.06 & 16.23 & 3.34 & 2.27 & 3.238 & 2.645\\
(e) & 0 & 6.44 & 6.27 & 5.85 & 5.73 & 0.406 & 0.395\\
    & 3 & 6.41 & 6.37 & 5.65 & 5.62 & 1.536 & 1.528\\
(f) & 0 & 7.69 & 7.64 & 7.39 & 7.12 & 1.061 & 1.055\\
    & 3 & 9.16 & 9.51 & 4.51 & 4.34 & 2.842 & 2.830\\
\bottomrule
\end{tabular}
\end{table}

Two departures from this common picture are informative. In case (d), the risk-neutral designs of the two methods are practically equivalent, but for $\eta=1,2,3$ DeepONet-RTO attains a lower mean with a larger standard deviation, so that $J_\eta$ is $10.66\%$, $15.96\%$ and $22.40\%$ higher. From $\eta=0$ to $3$ its standard deviation still decreases by $57.6\%$, against $72.1\%$ for FEM-RTO: the neural design captures most, but not all, of the robustness gain. This is the case with the largest stochastic dimension and with the smallest relative compliance spread of all robust designs ($\sigma_C/\mu_C\approx1.4$--$1.8\%$ for FEM-RTO; for comparison, in case (c), where all gaps remain below 5\%, the relative spread is 2.7--4.1\%). If the surrogate error scales with the compliance itself, this is the regime in which Proposition~\ref{prop:pert} predicts the largest relative demand on the surrogate; this statement concerns a fixed design and does not bound the gap between the two optimized designs. In case (e), the DeepONet-RTO mean and standard deviation both decrease slightly from $\eta=0$ to $3$, so a monotone mean--spread trade-off is not observed in every finite-budget run.

\begin{table}[!htbp]
\centering\footnotesize
\caption{Computing time and objective gap of DeepONet-RTO relative to FEM-RTO.}
\label{tab:eff}
\begin{tabular}{@{}ccccccc@{}}
\toprule
& & & \multicolumn{2}{c}{Time (min)} & & \\
\cmidrule(lr){4-5}
Case & $N$ & $\eta$ & DeepONet-RTO & FEM-RTO & Time change (\%) & $J_\eta$ gap (\%)\\
\midrule
(a) & 32 & 0 & 2.52 & 1.75 & $+43.5$ & $+0.55$\\
    &    & 3 & 2.53 & 1.73 & $+46.1$ & $+0.18$\\
(b) & 32 & 0 & 2.48 & 1.80 & $+37.5$ & $+1.75$\\
    &    & 3 & 2.49 & 1.75 & $+42.2$ & $+4.15$\\
(c) & 128 & 0 & 3.44 & 4.06 & $-15.2$ & $+0.78$\\
    &     & 1 & 3.43 & 4.04 & $-15.1$ & $+2.03$\\
    &     & 2 & 3.45 & 4.08 & $-15.4$ & $+4.32$\\
    &     & 3 & 3.38 & 4.04 & $-16.3$ & $+4.81$\\
(d) & 128 & 0 & 3.38 & 4.06 & $-16.9$ & $+0.24$\\
    &     & 1 & 3.25 & 4.07 & $-20.2$ & $+10.66$\\
    &     & 2 & 3.33 & 4.09 & $-18.7$ & $+15.96$\\
    &     & 3 & 3.26 & 4.04 & $-19.4$ & $+22.40$\\
(e) & 32 & 0 & 3.74 & 14.46 & $-74.1$ & $+2.84$\\
    &    & 3 & 3.77 & 14.48 & $-74.0$ & $+0.53$\\
(f) & 128 & 0 & 5.42 & 56.39 & $-90.4$ & $+0.54$\\
    &     & 3 & 5.63 & 56.35 & $-90.0$ & $+0.44$\\
\bottomrule
\end{tabular}
\end{table}

Table~\ref{tab:eff} combines the computing time with the objective gap. Three regimes appear. \emph{(i) Small sample sizes in two dimensions.} At $N=32$ on the $240\times120$ cantilever mesh, a sparse direct solve is cheap and the neural state iteration does not pay off: DeepONet-RTO is 38--46\% slower, with objective gaps of 0.2--4.2\%. FEM-RTO is the better choice here, and the same holds for case (c) at $N=32$ and $N=80$ (Table~\ref{tab:scaling}). \emph{(ii) Large sample sizes in two dimensions.} At $N=128$, DeepONet-RTO reduces the computing time by 15--16\% in case (c) and by 17--20\% in case (d). The objective gap is 0.2--0.8\% for the risk-neutral designs and stays below 5\% for all weights in case (c); only the three-load bridge with $\eta\ge1$ shows larger gaps, discussed above. \emph{(iii) Three dimensions.} The time is reduced by 74\% for the cantilever (case (e)) and by 90\% for the bridge (case (f); 56.4 to 5.4 min at $\eta=0$), with objective gaps of 0.4--2.8\%, and at most 0.54\% in case (f). This is the regime in which the shared spatial basis of Remark~\ref{rem:cost} is most effective: the cost of FEM-RTO grows with both the number of realizations and the number of unknowns, whereas the neural state cost depends mainly on $N_c$, $K_u$ and $P$. Altogether, the objective gap is below 5\% in 13 of the 16 comparisons and below 3\% for every risk-neutral design and in all three-dimensional cases, and DeepONet-RTO is faster in all twelve comparisons with $N=128$ or in three dimensions.

\begin{figure}[!htbp]
\centering
\begin{subfigure}[b]{.32\linewidth}\centering\includegraphics[width=\linewidth]{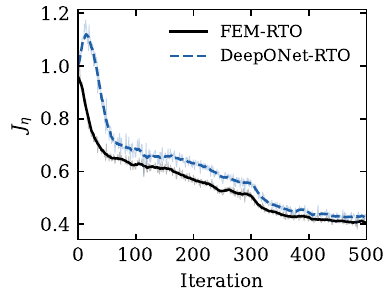}\caption{Case (a), $J_\eta$, $\eta=0$}\end{subfigure}\hfill
\begin{subfigure}[b]{.32\linewidth}\centering\includegraphics[width=\linewidth]{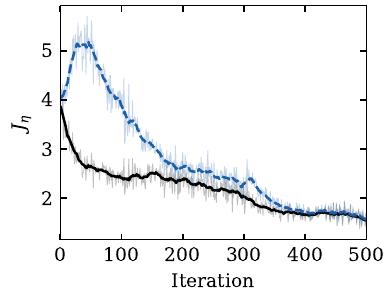}\caption{Case (a), $J_\eta$, $\eta=3$}\end{subfigure}\hfill
\begin{subfigure}[b]{.32\linewidth}\centering\includegraphics[width=\linewidth]{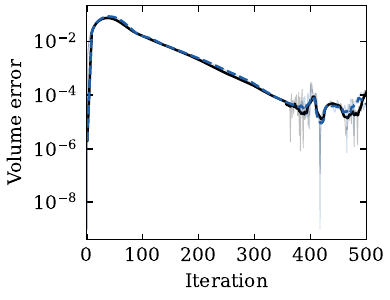}\caption{Case (a), volume error, $\eta=3$}\end{subfigure}\\[2mm]
\begin{subfigure}[b]{.32\linewidth}\centering\includegraphics[width=\linewidth]{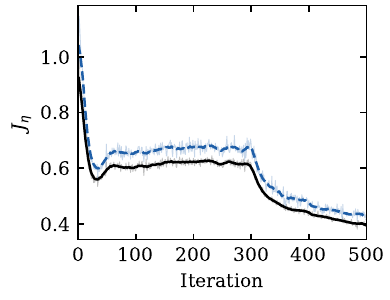}\caption{Case (e), $J_\eta$, $\eta=0$}\end{subfigure}\hfill
\begin{subfigure}[b]{.32\linewidth}\centering\includegraphics[width=\linewidth]{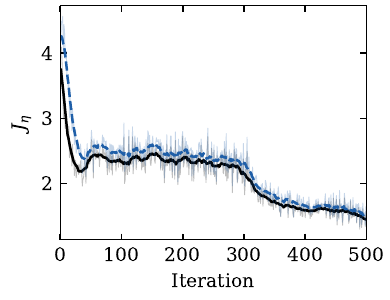}\caption{Case (e), $J_\eta$, $\eta=3$}\end{subfigure}\hfill
\begin{subfigure}[b]{.32\linewidth}\centering\includegraphics[width=\linewidth]{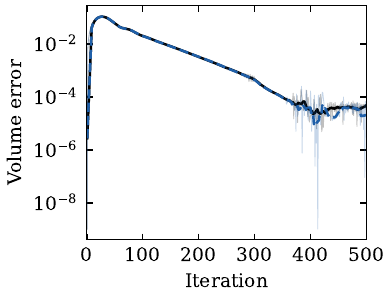}\caption{Case (e), volume error, $\eta=3$}\end{subfigure}\\[2mm]
\begin{subfigure}[b]{.32\linewidth}\centering\includegraphics[width=\linewidth]{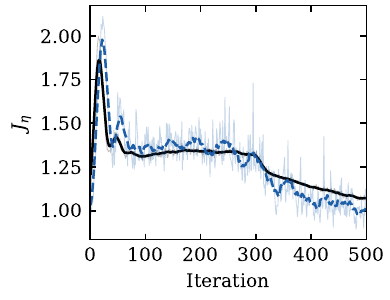}\caption{Case (f), $J_\eta$, $\eta=0$}\end{subfigure}\hfill
\begin{subfigure}[b]{.32\linewidth}\centering\includegraphics[width=\linewidth]{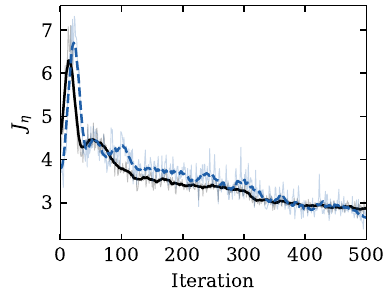}\caption{Case (f), $J_\eta$, $\eta=3$}\end{subfigure}\hfill
\begin{subfigure}[b]{.32\linewidth}\centering\includegraphics[width=\linewidth]{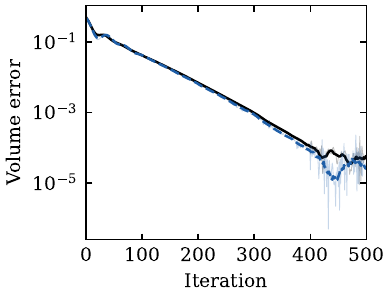}\caption{Case (f), volume error, $\eta=3$}\end{subfigure}\\[2mm]
\caption{Optimization histories for cases (a), (e) and (f). The first two columns show the objective $J_\eta$ for $\eta=0$ and $\eta=3$, respectively, and the third column shows the volume error for $\eta=3$. Thin lines show per-iteration values computed on the current random samples (FE for FEM-RTO and DeepONet for DeepONet-RTO); thick lines show 15-iteration moving averages (black solid: FEM-RTO; blue dashed: DeepONet-RTO). The objective is evaluated using the final weight $\eta$, and the volume error is $|\int_D\phi\,\mathrm{d}x-V_f|D||$, evaluated on the grid used for the volume penalty.}
\label{fig:hist}
\end{figure}

{\emph{Optimization histories.} Fig.~\ref{fig:hist} shows the objective and volume-error histories for cases (a), (e) and (f), evaluated at each iteration using the current random samples (FE for FEM-RTO and DeepONet for DeepONet-RTO). Both methods follow similar optimization trajectories, including the changes near iteration 300 induced by the continuation schedules. In case (a) with $\eta=3$, the standard-deviation terms of the two methods differ by up to 50\% near iteration 50. However, the influence on the design update is limited because $\eta_n$ is still small, and the relative discrepancy decreases as the design converges, reaching 1.4\% in the final iteration. In case (f), the DeepONet values fluctuate more between iterations, while their moving averages remain close to the FE values. The volume errors decrease similarly for both methods and remain below $5\times10^{-4}$ during the last 50 iterations in all cases.}

\subsection{Sample size and deterministic designs}
\label{sec:scaling}

Table~\ref{tab:scaling} examines the effect of the sample size in cases (c) and (f). As $N$ increases from 32 to 128, the DeepONet-RTO time remains nearly constant (3.43--3.47 min in 2D and 5.26--5.81 min in 3D), whereas the FEM-RTO time increases by factors of 2.78 and 3.81, respectively. Parallel processing does not remove this scaling, since each realization requires its own factorization. Consequently, the break-even sample size in 2D lies between $N=80$ and $N=128$, while in 3D DeepONet-RTO is faster at all tested sample sizes, reducing the computing time by 64\%, 80\% and 90\% at $N=32,64,128$, respectively. Meanwhile, the assessed $J_3$ varies by less than 1.4\% across the tested sample sizes for each method, indicating that increasing $N$ has little effect on the final objective value. Larger sample sizes do not consistently improve the final $J_\eta$ within the fixed iteration budget; these runs compare final designs and do not measure the sampling error at a fixed design. The main benefit of a larger $N$ is a more reliable estimate of the statistics during optimization, which DeepONet-RTO can obtain at little additional computational cost.

\begin{table}[!htbp]
\centering\footnotesize
\caption{Effect of the sample size $N$ in cases (c) and (f): computing time averaged over the tested $\eta$ and assessed $J_3$ of the robust designs ($\eta=3$).}
\label{tab:scaling}
\begin{tabular}{@{}cccccc@{}}
\toprule
& & \multicolumn{2}{c}{Time (min)} & \multicolumn{2}{c}{$J_3$}\\
\cmidrule(lr){3-4}\cmidrule(l){5-6}
Case & $N$ & DeepONet-RTO & FEM-RTO & DeepONet-RTO & FEM-RTO\\
\midrule
(c) & 32 & 3.44 & 1.46 & 1.695 & 1.593\\
    & 80 & 3.47 & 2.75 & 1.678 & 1.596\\
    & 128 & 3.43 & 4.05 & 1.672 & 1.596\\
(f) & 32 & 5.26 & 14.80 & 2.839 & 2.833\\
    & 64 & 5.81 & 28.62 & 2.843 & 2.831\\
    & 128 & 5.53 & 56.37 & 2.842 & 2.830\\
\bottomrule
\end{tabular}
\end{table}

The deterministic designs serve two purposes (Table~\ref{tab:mean}). First, assessed under the random inputs, they show whether a robust formulation is worthwhile for a given problem. In the bridges it clearly is: the robust DeepONet-RTO design ($\eta=3$) reduces $J_3$ by 68--92\% compared with the deterministic design, whereas the reduction is more modest (about 3--6\%) for the cantilevers, which involve only one random parameter. Second, each method also solves the same deterministic problem with the nominal input, so the ratio of the robust to the deterministic computing time measures the extra cost of accounting for uncertainty. For FEM-RTO, this ratio is 2.8--41, because each realization requires a separate FE solve and factorization. For DeepONet-RTO, it is 0.96--1.05 in all six cases, indicating that accounting for uncertainty adds little to its overall computational cost. For a purely deterministic problem, FEM-RTO is cheaper (0.6--1.4 min versus 2.4--5.6 min), and the neural approach is not advocated for that purpose.

\begin{table}[!htbp]
\centering\footnotesize
\caption{Deterministic versus robust ($\eta=3$) designs: assessed $J_3$ of the DeepONet-RTO designs and ratio of robust to deterministic computing time.}
\label{tab:mean}
\begin{tabular}{@{}cccccc@{}}
\toprule
& \multicolumn{3}{c}{$J_3$ (DeepONet-RTO)} & \multicolumn{2}{c}{Time ratio robust/deterministic}\\
\cmidrule(lr){2-4}\cmidrule(l){5-6}
Case & Deterministic & Robust & Reduction (\%) & DeepONet-RTO & FEM-RTO\\
\midrule
(a) & 1.737 & 1.646 & 5.3 & 1.00 & 2.76\\
(b) & 1.670 & 1.571 & 6.0 & 1.04 & 2.80\\
(c) & 10.590 & 1.672 & 84.2 & 1.05 & 6.43\\
(d) & 41.461 & 3.238 & 92.2 & 0.96 & 6.47\\
(e) & 1.577 & 1.536 & 2.6 & 0.98 & 16.25\\
(f) & 8.878 & 2.842 & 68.0 & 1.00 & 40.67\\
\bottomrule
\end{tabular}
\end{table}

\subsection{Accuracy of the DeepONet state}
\label{sec:frozen}

\begin{figure}[!htbp]
\centering
\begin{subfigure}[b]{.43\linewidth}\centering\includegraphics[width=\linewidth]{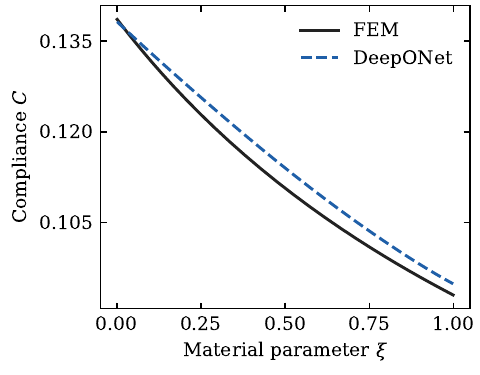}\caption{Case (a), $\eta=3$}\end{subfigure}\hspace{4mm}
\begin{subfigure}[b]{.43\linewidth}\centering\includegraphics[width=\linewidth]{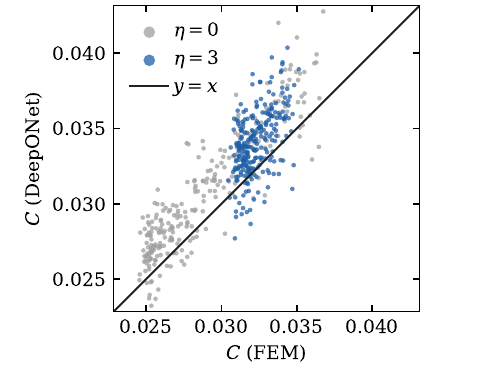}\caption{Case (c), $\eta=0$ and $\eta=3$}\end{subfigure}\\[2mm]
\begin{subfigure}[b]{.43\linewidth}\centering\includegraphics[width=\linewidth]{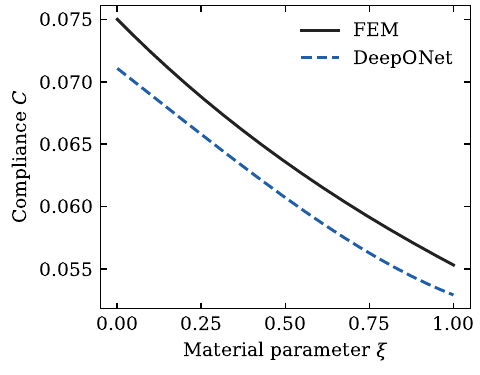}\caption{Case (e), $\eta=3$}\end{subfigure}\hspace{4mm}
\begin{subfigure}[b]{.43\linewidth}\centering\includegraphics[width=\linewidth]{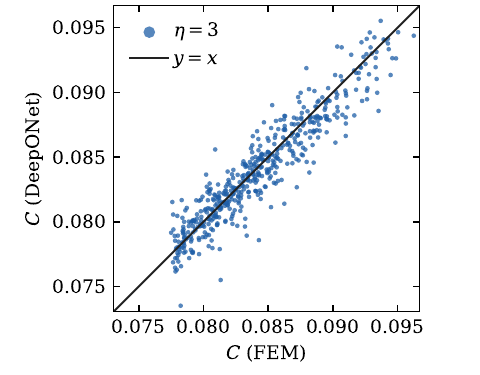}\caption{Case (f), $\eta=3$}\end{subfigure}
\caption{Frozen-state compliance: response curves over the scalar input (left column; FEM solid, DeepONet dashed) and paired realizations against the identity (right column). For case (c) the risk-neutral ($\eta=0$, grey) and robust ($\eta=3$, blue) designs are shown together: the scatter of the error is similar, whereas the true spread of the robust design is much smaller.}
\label{fig:frozen}
\end{figure}

The design comparison above assesses the final optimization results. To evaluate DeepONet as a state solver, we freeze the final DeepONet-RTO design and state network for each case at $\eta=0$ and $\eta=3$, and compare the network predictions with FE solutions on the same designs and realizations. Table~\ref{tab:acc} addresses three questions: how accurately the network predicts the state, why the standard deviation can be inaccurate despite accurate state predictions, and how sensitivity errors affect the gradients used in optimization. Fig.~\ref{fig:frozen} illustrates these aspects for four representative cases.

\begin{table}[!htbp]
\centering\footnotesize
\caption{Frozen DeepONet versus FE on the same final designs and realizations. $e_u$: mean relative $L^2$ displacement error in the solid region $\{\phi\ge0.5\}$; $\Delta\mu,\Delta\sigma$: signed relative errors in the mean and standard deviation of compliance, respectively; $r=\sw(\delta)/\sw(C)$, with $\delta=\widetilde C-C$: ratio of the surrogate-error spread to the FE compliance spread; $e_\zeta$: relative Euclidean error of the gradient of $J_\eta$ with respect to the design-network parameters $\zeta$, with the FE gradient as reference.}
\label{tab:acc}
\begin{tabular}{@{}ccccccc@{}}
\toprule
& & \multicolumn{2}{c}{State} & \multicolumn{2}{c}{Spread} & Sensitivity\\
\cmidrule(lr){3-4}\cmidrule(lr){5-6}\cmidrule(l){7-7}
Case & $\eta$ & $e_u$ (\%) & $\Delta\mu$ (\%) & $\Delta\sigma$ (\%) & $r$ & $e_\zeta$ (\%)\\
\midrule
(a) & 0 & 2.77 & $+2.52$ & $-1.35$ & 0.07 & 14.6\\
    & 3 & 4.86 & $+2.22$ & $-2.40$ & 0.07 & 19.5\\
(b) & 0 & 7.26 & $+2.34$ & $-0.52$ & 0.05 & 15.5\\
    & 3 & 10.97 & $+0.66$ & $-7.60$ & 0.08 & 32.6\\
(c) & 0 & 4.08 & $+6.57$ & $+17.74$ & 0.49 & 11.5\\
    & 3 & 3.98 & $+5.43$ & $+101.12$ & 1.72 & 59.1\\
(d) & 0 & 7.74 & $+3.06$ & $+22.22$ & 0.76 & 16.1\\
    & 3 & 4.06 & $+0.36$ & $+91.79$ & 1.62 & 82.1\\
(e) & 0 & 6.52 & $-5.11$ & $-5.63$ & 0.06 & 10.7\\
    & 3 & 6.16 & $-4.63$ & $-4.45$ & 0.05 & 9.1\\
(f) & 0 & 7.38 & $-0.13$ & $-1.13$ & 0.24 & 4.3\\
    & 3 & 7.94 & $-0.32$ & $-2.90$ & 0.35 & 5.3\\
\bottomrule
\end{tabular}
\end{table}

\emph{State and compliance.} The frozen networks predict the displacement field in the solid region with relative errors of 3--11\%, while the mean compliance error remains below 6.6\% in all cases. In the scalar-input cantilevers, the prediction error is nearly a uniform shift of the response curve (Fig.~\ref{fig:frozen}, left), consistent with Proposition~\ref{prop:pert}, which shows that a constant additive bias does not affect the compliance spread.

\emph{Standard deviation.} The standard-deviation error is generally modest for small $r$, remaining below 8\% in most cases with $r<0.5$, although it reaches 17.74\% in case (c) at $\eta=0$. In case (d), the error is already 22.22\% at $\eta=0$ with $r=0.76$. The largest errors occur for the robust bridge designs (c) and (d) at $\eta=3$, where $r>1.5$ and $|\Delta\sigma|$ exceeds 90\%, although the displacement errors remain about 4\%. The reason is the smaller true compliance spread. In case (c), $\sw(\delta)\approx1.7$--$1.8\times10^{-3}$ at both $\eta=0$ and $\eta=3$, whereas $\sw(C)$ drops from $3.4\times10^{-3}$ to $1.1\times10^{-3}$. Since $\delta$ is nearly uncorrelated with $C$ ($|\varrho|\le0.03$), \eqref{eq:sigrel} with $\varrho=0$ and $r=1.72$ and $1.62$ gives relative errors of about $99\%$ and $90\%$, close to the observed values of $+101\%$ and $+92\%$ in cases (c) and (d), respectively. The results for case (d) further illustrate this effect: as $\eta$ increases from 0 to 3, $r$ increases from 0.76 to 1.62 and $\Delta\sigma$ from $+22\%$ to $+92\%$. By \eqref{eq:beta}, the resulting increase in $\eta$ and the decrease in $\sigma_C$ also amplify the upper bound on the robust-weight error, making the weights more sensitive to surrogate errors.

\emph{Sensitivity.} The relative error of the gradient with respect to the design-network parameters, $e_\zeta$, is 4--33\% (cosine similarity $\ge0.95$) in all cases except the robust bridge designs (c) and (d) at $\eta=3$, where it increases to 59\% and 82\% (cosine similarity 0.89 and 0.70), respectively. These larger errors are consistent with the overestimated standard-deviation contribution to the sensitivity, cf.\ \eqref{eq:gerr}. Nevertheless, the gradients remain reasonably aligned with the FE gradients, which helps explain why the optimized designs remain close to the FE designs in most cases. The gradient error and the final objective gap measure different quantities, however: at $\eta=3$ the gaps are 4.81\% in case (c) and 22.40\% in case (d).

\begin{remark}[Scope of the timing results]
The computing times refer to the hardware and implementations used here. With more parallel computing resources, FEM-RTO could solve more realizations simultaneously and become faster, shifting the break-even sample sizes accordingly. Its cost, however, remains proportional to the number of realizations and grows with the mesh size, because each realization requires its own factorization. The cost of DeepONet-RTO is dominated by the shared spatial basis and depends only weakly on the number of realizations, which is the structural advantage exploited in this work; sample-dependent coefficients and energies are still computed for every realization (Remark~\ref{rem:cost}).
For scalar random parameters entering affinely, as in cases (a), (b) and (e), stochastic collocation with a few nodes, reduced-order models, or solvers that reuse a preconditioner across realizations can considerably reduce the cost of FEM-RTO. The speed-ups reported here are therefore relative to the sampling-based baseline considered in this work; the advantage of DeepONet-RTO is most relevant for the high-dimensional cases (c), (d) and (f), where such alternatives are less effective.
\end{remark}

\section{Conclusions}
\label{sec:conclusions}

We presented DeepONet-RTO, a fully neural method for robust compliance topology optimization in which an online, label-free DeepONet supplies the states and sensitivities of all random realizations through one shared spatial basis. The method alternates between two losses: the state update minimizes the sampled potential energy at a fixed design, and the design update combines the resulting robust sensitivity with the phase-field regularization. Compared with an FE counterpart that differs only in the state solver, its cost depends only weakly on the sample size, so that it is considerably faster for large sample sizes and in three dimensions, while its designs, assessed by an independent FE analysis, are close to the FE designs in most cases. The analysis and the frozen-network tests show that an accurate mean compliance does not imply an accurate standard deviation: the latter is governed by the surrogate-error fluctuation relative to the compliance spread, so that robust designs with a small spread place the highest demand on the surrogate. FEM-RTO remains preferable for small two-dimensional or purely deterministic problems. Future work includes error control that targets this ratio, hybrid schemes that correct the sample statistics with a few FE solves, and larger three-dimensional problems.

\section*{CRediT authorship contribution statement}
\textbf{Jing Li:} Conceptualization, Methodology, Software, Investigation, Formal analysis, Visualization, Writing -- original draft. \textbf{Olga Mula:} Methodology, Formal analysis, Writing -- review \& editing. \textbf{Helin Gong:} Methodology, Validation, Writing -- review \& editing. \textbf{Shengfeng Zhu:} Conceptualization, Methodology, Supervision, Funding acquisition, Writing -- review \& editing.

\section*{Declaration of competing interest}
The authors declare that they have no known competing financial interests or personal relationships that could have appeared to influence the work reported in this paper.

\section*{Funding}
\begin{sloppypar}
  This work was supported in part by the National Key Basic Research Program (2022YFA1004402), the National Natural Science Foundation of China under grant No. 12471377, and the Science and Technology Commission of Shanghai Municipality (No. 22DZ2229014).
\end{sloppypar}

\section*{Declaration of generative AI and AI-assisted technologies in the manuscript preparation process}
The authors used Claude (Anthropic) to improve the language and assist in drafting the text and figures. ChatGPT (OpenAI) also assisted with manuscript revision and consistency checks. The authors reviewed and edited the output and take full responsibility for the published content.
\section*{Data availability}
The source code and the data of this study will be available upon reasonable request.

\end{document}